\documentclass[11pt,a4paper]{article}

\usepackage{fullpage}
\usepackage[margin=2cm]{geometry}
\usepackage[T1]{fontenc}
\usepackage[utf8]{inputenc}
\usepackage{lmodern,microtype,setspace}
\usepackage[authoryear,round]{natbib}

\usepackage{amsmath,amssymb,amsthm,mathtools,mathrsfs}
\usepackage{stackengine,nicefrac}
\usepackage{booktabs,longtable,array,enumitem,float}
\usepackage{needspace}
\usepackage{xcolor}
\usepackage[colorlinks=true,allcolors=blue]{hyperref}
\usepackage{aliascnt}
\usepackage[nameinlink,noabbrev]{cleveref}
\hypersetup{bookmarksdepth=3}
\setlist{itemsep=2pt,topsep=4pt}

\newtheorem{Theorem}{Theorem}
\Crefname{Theorem}{Theorem}{Theorems}

\newcommand{\SharedTheorem}[2]{%
    \newaliascnt{#1}{Statement}%
    \newtheorem{#1}[#1]{#1}%
    \aliascntresetthe{#1}%
    \Crefname{#1}{#1}{#2}}
\SharedTheorem{Conjecture}{Conjectures}
\SharedTheorem{Lemma}{Lemmas}
\SharedTheorem{Corollary}{Corollaries}
\SharedTheorem{Proposition}{Propositions}
\SharedTheorem{Definition}{Definitions}
\SharedTheorem{Example}{Examples}

\Crefname{Remark}{Remark}{Remarks}

\newtheorem*{Notation}{Notation}

\crefname{ExternalTheorem}{external theorem}{external theorems}
\Crefname{ExternalTheorem}{External Theorem}{External Theorems}

\newcommand{\A}{\mathcal{A}}
\renewcommand{\H}{\mathcal{H}}
\newcommand{\B}{\mathcal{B}}
\newcommand{\C}{\mathcal{C}}
\newcommand{\D}{\mathcal{D}}
\newcommand{\I}{\mathcal{I}}

\newcommand{\E}{\mathcal{E}}

\newcommand{\G}{\mathcal{G}}

\newcommand{\K}{\mathcal{K}}

\renewcommand{\L}{\mathcal{L}}

\renewcommand{\S}{\mathcal{S}}

\newcommand{\U}{\mathcal{U}}

\newcommand{\W}{\mathcal{W}}
\newcommand{\X}{\mathcal{X}}

\newcommand{\NN}{\mathbb{N}}
\newcommand{\PP}{\mathbb{P}}
\newcommand{\EE}{\mathbb{E}}

\newcommand{\RR}{\mathbb{R}}

\newcommand{\BFa}{\mathbf{a}}
\newcommand{\BFA}{\mathbf{A}}
\newcommand{\BFx}{\mathbf{x}}

\newcommand{\BFCA}{\boldsymbol{\mathcal{A}}}

\newcommand{\BS}{\textnormal{BS}}
\newcommand{\Pure}{\textnormal{P}}
\newcommand{\PBS}{\textnormal{PBS}}
\newcommand{\Succ}{\textnormal{Succ}}

\newcommand{\until}{\,..\,}
\newcommand{\eps}{\varepsilon}
\newcommand{\given}{\,|\,}

\newcommand{\defas}{\coloneqq}
\newcommand{\givenm}{\,\middle|\,}

\newcommand{\bs}{\boldsymbol\sigma}

\newcommand{\ind}{\mathbf{1}}

\newcommand{\play}{\omega}
\newcommand{\Plays}{\Omega}

\allowdisplaybreaks{}

\title{
$\eps$-Consistent Nash Equilibria in Weakly Communicating Multiplayer Partially Observable Stochastic Games with Borel Payoffs}
\author{
    Krishnendu Chatterjee\thanks{Institute of Science and Technology Austria, Austria.}
        \and
    David Lurie\footnotemark[1]
}
\date{\today}

\begin{document}
\maketitle

\begin{abstract}
    We study the existence of approximate consistent Nash equilibria in multiplayer partially observable stochastic games (MPOSGs) with Borel prefix-independent payoffs.
    An approximate consistent Nash equilibrium is a strategy profile in which, after every history that occurs with positive probability, no player who changes only their own strategy can improve their payoff by more than a small amount.
    We introduce weakly communicating MPOSGs, in which, for every player, any two nonempty closed regions of the belief space where the player and their opponents can respectively keep the belief forever must overlap.
    We show that, for every initial belief and $\eps>0$, every weakly communicating MPOSG admits an $\eps$-consistent Nash equilibrium that is pure on the path.
    We establish that this class contains weakly communicating Markov decision processes and unichain MPOSGs.
    Finally, we show that, in general MPOSGs, approximate consistent Nash equilibria that are pure on the path need not exist.
\end{abstract}

\section{Introduction}\label{Section: Introduction}

    Many economic outcomes result from strategic interactions among players whose payoffs depend on each other's decisions~\citep{myerson1999nash}.
    The rise of multiagent artificial intelligence makes such interactions even more prevalent.
    The central solution concept in game theory is the \emph{Nash equilibrium}, that is, a strategy profile in which no player can improve their payoff by changing only their own strategy.
    Its applications range from resource competition~\citep{
    boix2021multiplayer} and electoral competition~\citep{osborne1996model} to online auctions~\citep{
    varian2007position}.

    Games with a single interaction, that is, \emph{one-shot games}, always admit a Nash equilibrium when there are finitely many players and actions~\citep{par-Nash}, but need not admit one in pure strategies~\citep{vonneumann1928zur}.
    \emph{Multiplayer stochastic games} extend this framework to repeated interactions in an evolving environment~\citep{shapley1953stochastic,fink1964equilibrium}.
    At every stage, the players observe the current state and simultaneously select actions.
    The state and the actions then determine the stage payoffs and the transition to the next state.
    Yet optimal strategies need not exist even in the two-player zero-sum setting with long-run average payoffs~\citep{blackwell1968big}, whereas $\eps$-optimal strategies always do~\citep{mertens1981stochastic}.
    This motivates the study of $\eps$-Nash equilibria, in which no player can gain more than $\eps$ by changing only their own strategy.

    The existence of $\eps$-Nash equilibria remains a challenging question.
    For discounted payoffs~\citep{fink1964equilibrium} and safety payoffs~\citep{secchi2002stay}, Nash equilibria exist in multiplayer stochastic games.
    For long-run average payoffs, $\eps$-Nash equilibria exist in two-player stochastic games~\citep{vieille2000two1,vieille2000two2} and in three-player absorbing stochastic games~\citep{solan1999three}.
    However, the existence of $\eps$-Nash equilibria is open for stochastic games with three or more players.
    Even in the simple class of quitting games~\citep{solan2001quitting}, in which each player only decides whether to end the game, the problem remains open for four or more players.

    To study this problem, we consider \emph{multiplayer partially observable stochastic games} (MPOSGs) with Borel payoffs.
    In MPOSGs, the players do not observe the state directly but through a public signal.
    Because actions are also public, the players share a common belief, that is, a probability distribution over the set of states.
    They generalize well-known models, including stochastic games~\citep{shapley1953stochastic}, Markov decision processes~\citep{puterman1994}, and partially observable Markov decision processes~\citep{astromOptimalControlMarkov1965}.
    Borel payoffs generalize classical payoffs, including long-run average and parity payoffs~\citep{chatterjee2012survey}.
    This model is relevant in many disciplines, including economics~\citep{renault2020hidden} and multiagent learning~\citep{
    hansen2004dynamic}.
    We focus on the following two directions:
    \begin{itemize}
        \item
            \emph{Weakly communicating MPOSGs}.
                The first direction identifies the class of \emph{weakly communicating MPOSGs} (\Cref{Definition: Weakly Communicating MPOSG}).
                This subclass leverages the notion of dominions, previously introduced by \citet{jurdzinski2008deterministic} for parity games and later adapted to stochastic games~\citep{hochart2019accretive,akian2020game}.
                Informally, a dominion is a nonempty set of states in which a group of players can keep the state, regardless of the actions of the other players.
                We introduce dominions in MPOSGs as closed sets of beliefs in which a player or their opponents can keep the belief (\Cref{Definition: Dominions}).
                Weak communication then requires that every dominion of a player overlaps every dominion of their opponents.
                This class contains weakly communicating Markov decision processes~\citep{puterman1994} (\Cref{Definition: Weakly Communicating MDP}) and unichain MPOSGs (\Cref{Definition: Unichain MPOSG}), as proved in \Cref{Proposition: Weakly communicating MDP} and \Cref{Proposition: Unichain MPOSG}.
        
        \item
            \emph{$\eps$-consistent Nash equilibria}.
                The second direction strengthens $\eps$-Nash equilibria (\Cref{Definition: Nash equilibrium}) to $\eps$-consistent Nash equilibria (\Cref{Definition: Consistent Nash equilibrium}) motivated by the notion of consistent equilibrium introduced by \citet{lehrer1998epsilon} and the earlier work of \citet{radner1986can} on the repeated prisoners' dilemma.
                A strategy profile is an \emph{$\eps$-consistent Nash equilibrium} if, after every history that occurs with positive probability under this profile, no player who changes only their own strategy from that history onward can increase their conditional expected payoff by more than $\eps$.
                In other words, an $\eps$-consistent Nash equilibrium remains an $\eps$-Nash equilibrium conditionally on every history that occurs with positive probability.
                Because a history of small but positive probability barely affects the payoff, an $\eps$-Nash equilibrium can prescribe suboptimal behavior after such a history, whereas an $\eps$-consistent Nash equilibrium excludes this behavior.
                We further require these $\eps$-consistent Nash equilibria to be \emph{pure on the path}, that is, to prescribe deterministic actions after every history that occurs with positive probability.

    \end{itemize}

    The main result of this paper (\Cref{Theorem: Weakly Communicating MPOSG has approx-NE}) shows that every weakly communicating MPOSG with Borel prefix-independent payoffs admits an approximate consistent Nash equilibrium that is pure on the path.
    The proof relies on the following three arguments:
    \begin{itemize}
        \item
            \emph{Reduction to multiplayer stochastic games}.
                First, we reduce MPOSGs to multiplayer stochastic games whose state space is the countable set of histories, following the approach of \citet{gimbert2016values}.
                Since the players do not observe the states, we replace the payoff of each player by its conditional expectation given the infinite history.
                \Cref{Lemma: Payoff in HMSG} shows that this conditional expectation is a Borel function of the infinite history that does not depend on the strategy profile.
                This function, called the \emph{observable payoff}, defines the payoffs of the reduced stochastic game.
                \Cref{Lemma: Reduction} then shows that the reduced stochastic game starting from a history has the same payoffs and minmax values as the MPOSG starting from the belief after this history.

        \item
            \emph{Constant minmax values}.
                Second, we establish the continuity of the minmax value of every player with respect to the initial belief (\Cref{Lemma: Continuity}) and derive a dynamic programming equation for this value (\Cref{Lemma: One-step minmax identity}).
                Combining these two properties, we show that the sets of beliefs attaining the maximum and minimum of the minmax value are dominions of the player and their opponents, respectively.
                By weak communication, these two dominions intersect.
                Therefore, the maximum and minimum of the minmax value coincide and thus the minmax value is constant (\Cref{Lemma: Constant minmax}).

        \item
            \emph{Construction of the equilibrium}.
                Third, we construct a pure strategy profile under which every player obtains at least their minmax value minus $\eps/2$ after every history of positive probability (\Cref{Lemma: Pure acceptable profile}).
                By \citet{par-FS}, the reduced stochastic game admits a strategy profile that satisfies this property but is not necessarily pure.
                Since the minmax values are constant, martingale convergence extends these guarantees to almost-sure lower bounds on the observable payoffs.
                By the equivalence between behavioral strategies and probability distributions over pure strategies~\citep{aumann1964mixed}, there exists a pure strategy profile that preserves these lower bounds.
                The equilibrium follows this pure strategy profile until a deviation occurs and then follows a punishment strategy profile.
                Because the action profiles are public and this profile is pure, all the players observe every deviation.
                By definition of the minmax value, the punishment strategy profile limits the payoff of the deviating player to their minmax value plus $\eps/2$, which does not depend on the belief.
                Therefore, after every history of positive probability under the resulting profile, no player can gain more than $\eps$ by changing only their own strategy.
                This completes the construction of an $\eps$-consistent Nash equilibrium that is pure on the path.

    \end{itemize}

    To the best of our knowledge, \Cref{Theorem: Weakly Communicating MPOSG has approx-NE} is the first positive result for a general subclass of MPOSGs with Borel prefix-independent payoffs.
    The following examples illustrate the tightness of this result.
    First, MPOSGs need not admit an $\eps$-consistent Nash equilibrium that is pure on the path in general (\Cref{Example: impossibility}).
    Second, \Cref{Example: Purity off the path} shows that purity on the path cannot be replaced by purity, even for weakly communicating MPOSGs with uninformative signals.
    Third, weakly communicating MPOSGs without prefix independence need not admit an $\eps$-consistent Nash equilibrium that is pure on the path (\Cref{Example: Necessity of prefix independence}).
    Finally, exact Nash equilibria need not exist, even in Markov decision processes with Borel prefix-independent payoffs, as shown in~\citet[Section~2.3]{ashkenazi2022existence}.

\paragraph{Related Literature}
    Our work relates to two lines of research: the existence of equilibria and structural conditions in stochastic games.

    The first line of research studies the existence of equilibria.
    For two players, \citet{flesch2023equilibrium} proved that stochastic games with Borel prefix-independent payoffs admit $\eps$-Nash equilibria, extending the results of \citet{vieille2000two1,vieille2000two2} for long-run average payoffs and the results of \citet{chatterjee2005twoplayer} for parity payoffs.
    \citet{neyman1998equilibria} proved that repeated games with a fixed hidden state and public signals admit $\eps$-Nash equilibria for long-run average payoffs.
    \citet{lehrer1998epsilon} introduced $\eps$-consistent Nash equilibria and established their existence in absorbing stochastic games.
    \citet{flesch2014nonexistence} proved that subgame-perfect $\eps$-equilibria need not exist even in perfect-information games with Borel payoffs.
    For multiplayer settings, \citet{solan2002correlated} proved that stochastic games with long-run average payoffs admit extensive-form correlated $\eps$-equilibria.
    \citet{mashiah2015correlated} extended this result to Borel payoffs.
    \citet{par-FS} proved that stochastic games with countably many states and Borel payoffs admit a strategy profile under which every player obtains at least their minmax value minus $\eps$ after every history.
    \citet{ashkenazi2022existence} proved that repeated games with tail-measurable payoffs admit $\eps$-Nash equilibria.
    They later established the existence of $\eps$-Nash equilibria that are pure on the path when the minmax values do not depend on the history~\citep{ashkenazi2025regularity}.
    Both \citet{ashkenazi2022existence} and \citet{ashkenazi2025regularity} considered repeated games in which a pure strategy profile induces a single play.
    However, even a pure strategy profile in MPOSGs may induce multiple plays and thus their constructions do not directly extend to MPOSGs.

    The second line of research focuses on structural conditions on the dynamics of the game.
    For Markov decision processes, \citet[Section~8.3]{puterman1994} studied the weakly communicating case, in which every state is either transient under every strategy or accessible from every other state.
    For two-player zero-sum stochastic games, \citet{akian2015ergodicity,akian2020game} and \citet{hochart2019accretive} proved that the value does not depend on the initial state when every dominion of one player overlaps every dominion of the other player.
    When the signals are uninformative, \citet{chatterjee2025ergodic} and \citet{venel2015commutative} proved the existence of the uniform value under an ergodicity condition and a commutativity condition, respectively.
    For multiplayer settings, \citet{rogers1969nonzero}, \citet{sobel1971noncooperative}, and \citet{federgruen1978n} proved that unichain stochastic games with long-run average payoffs admit stationary Nash equilibria.
    When the state is hidden, \citet{yamamoto2019stochastic} proved that, under a condition on the evolution of belief supports, the minmax values for discounted payoffs converge to limits independent of the initial belief as the discount factor tends to one.
    However, this convergence does not directly imply that the minmax values are independent of the initial belief for Borel prefix-independent payoffs.
    
\paragraph{Organization of the paper}
    The remainder of the paper is organized as follows.
    \Cref{Section: Preliminaries} presents multiplayer partially observable stochastic games and the main equilibrium concepts.
    \Cref{Section: Class Description and Main Results} introduces the class of weakly communicating MPOSGs and our main results.
    \Cref{Section: Weakly Communicating MPOSG admits approx-NE} proves that every weakly communicating MPOSG admits an approximate consistent Nash equilibrium that is pure on the path.

\section{Model Description and Equilibrium Concepts}\label{Section: Preliminaries}

\Cref{Subsection: Model description} presents \emph{multiplayer partially observable stochastic games} (MPOSGs) and \Cref{Subsection: Equilibrium Concepts} introduces equilibrium concepts.

\begin{Notation}
    Calligraphic letters (e.g., $\I,\H,\K,\S$) denote sets, their elements (e.g., $i$, $h$, $k$, $s$) appear in lowercase, and random variables use uppercase (e.g., $H$, $K$, $S$).
    Given a finite or countable set $\C$, let $\Delta(\C)$ be the set of probability distributions over $\C$ and let $\delta_c$ denote the Dirac measure at $c \in \C$.
    Given integers $a$ and $b$, the notation $[a \until b]$ represents the integer set $\{a,a+1,\ldots,b\}$.
    The set of real numbers is denoted by $\mathbb{R}$, while $\NN$ and $\NN^*$ represent the sets of natural numbers and positive natural numbers, respectively.
    Given a vector $b\in\RR^{|\K|}$, the $\ell_1$-norm is defined by $\left\|b\right\|_1 \defas \sum_{k\in\K}\left|b(k)\right|$.
\end{Notation}

\subsection{Model Description}\label{Subsection: Model description}

    \paragraph{Model}
        A \emph{multiplayer stochastic game} (MSG) is a tuple $\Gamma=\left(\I,\K,(\A_i)_{i\in\I},p,(f_i)_{i\in\I}\right)$, where:
        \begin{itemize}
            \item
                $\I$ is a nonempty finite set of players;

            \item
                $\K$ is a nonempty finite set of states;

            \item
                $\A_i$ is a nonempty finite set of actions for Player $i\in\I$, $\BFCA\defas\prod_{i\in\I}\A_i$ is the set of action profiles, and $\BFCA_{-i}\defas\prod_{j\in\I\setminus\{i\}}\A_j$ is the set of action profiles $\BFa_{-i}$ of the players other than Player $i$, with $\BFa=\left(a_i,\BFa_{-i}\right)$;

            \item
                $p\colon\K\times\BFCA\to\Delta(\K)$ is the transition function, where $p(k'\given k,\BFa)$ is the probability of moving from state $k$ to state $k'$ when the action profile $\BFa$ is played;

            \item
                $f_i\colon\Plays\to[0,1]$ is the Borel-measurable payoff function of Player $i\in\I$, where $\Plays\defas{(\K\times\BFCA)}^{\NN^*}$ is the set of plays endowed with the product topology.
        \end{itemize}

        A \emph{multiplayer partially observable stochastic game} (MPOSG) generalizes an MSG in that the players do not observe the state directly but a public signal from a nonempty finite set $\S$.
        More specifically, an MPOSG is a tuple $\Gamma=\left(\I,\K,(\A_i)_{i\in\I},\S,p,(f_i)_{i\in\I}\right)$, where the transition probability function $p\colon\K\times\BFCA\to\Delta(\K\times\S)$ draws the successor state $k'$ and the signal $s$ with probability $p(k',s\given k,\BFa)$.
        The payoff functions are defined on the set of plays $\Plays\defas{(\K\times\BFCA\times\S)}^{\NN^*}$, whose Borel $\sigma$-algebra is denoted by $\B(\Plays)$.
        An MPOSG is \emph{blind} if the set of signals is a singleton.
        An MPOSG has \emph{full information} if the signal is the state.

        The players share an \emph{initial belief} $b_1\in\Delta(\K)$, which is a probability distribution over the set of states.
        The MPOSG starting from $b_1$ is denoted by $\Gamma(b_1)$ and evolves as follows.
        An initial state $K_1$ is drawn according to $b_1$ without being revealed to the players.
        At each stage $m\in\NN^*$, every Player $i\in\I$ simultaneously selects an action $A_{m,i}\in\A_i$, yielding the action profile $\BFA_m \defas {(A_{m,i})}_{i\in\I}$.
        Subsequently, the successor state $K_{m+1}$ and the public signal $S_{m+1}$ are drawn according to $p(\cdot\given K_m,\BFA_m)$.
        Finally, the players observe the pair $(\BFA_m,S_{m+1})$, but not the state $K_{m+1}$.

    \paragraph{History}
        A \emph{history} before stage $m$ is a sequence of past action profiles and signals $(\BFa_1,s_2,\ldots,\BFa_{m-1},s_m)$.
        Because the action profiles and the signals are public, all the players observe the same history.
        The set of histories before stage $m$ is defined by $\H_m \defas {\left( \BFCA\times\S \right)}^{m-1}$ with ${\left( \BFCA\times\S \right)}^0 \defas \{\emptyset\}$, the set of all histories by $\H\defas\bigcup_{m\in\NN^*}\H_m$, and the set of infinite histories by $\H_\infty\defas\left(\BFCA\times\S\right)^{\NN^*}$.
        Moreover, given two histories $h_m\in\H_m$ and $h_{m'}\in\H_{m'}$, we denote their concatenation by $h_m\times h_{m'}\in\H_{m+m'-1}$ and write $h_m\times\H\defas\left\{h_m\times h\givenm h\in\H\right\}$.
        Similarly, given $h_m\in\H_m$ and $h_\infty\in\H_\infty$, we denote their concatenation by $h_m\times h_\infty\in\H_\infty$ and write $h_m\times\H_\infty\defas\left\{h_m\times h_\infty\givenm h_\infty\in\H_\infty\right\}$.
        A history $h_{m'}\in\H_{m'}$ is a \emph{strict prefix} of a history $h_m\in\H_m$ if $m'<m$ and $h_m=h_{m'}\times h$ for some history $h\in\H$.

    \paragraph{Strategy}
        We consider the following strategy classes:
        \begin{itemize}
            \item
                A \emph{(history-dependent) strategy} for Player $i\in \I$ is a mapping $\sigma_i\colon \H \rightarrow \Delta(\A_i)$, where $\sigma_i(a_i\given h_m)$ is the probability of choosing action $a_i\in\A_i$ given the history $h_m\in\H_m$.
                We write $\Sigma_i$ for the set of strategies of Player $i\in\I$ and $\boldsymbol{\Sigma}\defas\prod_{i\in\I}\Sigma_i$ for the set of strategy profiles.
                Given a Player $i\in\I$, the set of strategy profiles of the other players is $\boldsymbol{\Sigma}_{-i}\defas\prod_{j\in\I\setminus\{i\}}\Sigma_j$.
                We write $\bs=(\sigma_i,\bs_{-i})$ with $\sigma_i\in \Sigma_i$ and $\bs_{-i}=(\sigma_j)_{j\in\I\setminus\{i\}}\in\boldsymbol{\Sigma}_{-i}$.

            \item
                A \emph{belief-stationary strategy} for Player $i\in \I$ is a mapping $\sigma_i\colon \Delta(\K) \rightarrow \Delta(\A_i)$,
                where $\sigma_i(a_i\given b)$ is the probability of choosing action $a_i\in\A_i$ given the current belief $b\in\Delta(\K)$.
                The corresponding sets are denoted with a superscript $\BS$, e.g., $\Sigma_i^\BS$.
        \end{itemize}
        A \emph{pure} strategy (resp., \emph{pure belief-stationary} strategy) for Player $i\in\I$ is a mapping $\sigma_i\colon\H \rightarrow \A_i$ (resp., $\Delta(\K) \rightarrow \A_i$).
        The corresponding sets are denoted with a superscript $\Pure$ (resp., $\PBS$).
        In the full information setting, the belief-stationary strategy depends on the underlying state only and is simply called a \emph{stationary} strategy.

    \paragraph{Continuation strategy}
        Given a history $h_m\in\H_m$ with $m\in\NN^*$, the $h_m$-continuation of a strategy $\sigma_i\in\Sigma_i$ of Player $i\in\I$ is the strategy $\sigma_i[h_m]$ defined by $\sigma_i[h_m](h_{m'}) \defas \sigma_i(h_m\times h_{m'})$ for every $h_{m'}\in\H_{m'}$ with $m'\in\NN^*$.
        The $h_m$-continuation strategy profile of $\boldsymbol{\sigma}\in\boldsymbol{\Sigma}$ is defined by $\boldsymbol{\sigma}[h_m] \defas \left( \sigma_i[h_m] \right)_{i\in\I}$.
        Intuitively, $\boldsymbol{\sigma}[h_m]$ denotes the continuation of the strategy profile $\boldsymbol{\sigma}$ given that the history before stage $m$ is $h_m$.

    \paragraph{Probability measure}
        Given an initial belief $b_1\in\Delta(\K)$ and a strategy profile $\boldsymbol{\sigma}\in\boldsymbol{\Sigma}$, Kolmogorov's extension theorem guarantees the existence of a unique probability measure $\PP_{\boldsymbol{\sigma}}^{b_1}$ on $(\Plays,\B(\Plays))$.
        The corresponding expectation under this measure is denoted by $\EE_{\boldsymbol{\sigma}}^{b_1}$.
        A set $\E\subseteq\Plays$ (resp., $\W\subseteq\H_\infty$) is \emph{determined by the first $m$ stages} with $m\in\NN^*$ if $\E=\E'\times\Plays$ for some $\E'\subseteq{(\K\times\BFCA\times\S)}^m$ (resp., $\W=\W'\times\H_\infty$ for some $\W'\subseteq\H_{m+1}$) and \emph{determined by finitely many stages} if this holds for some $m\in\NN^*$.

    \paragraph{Random history}
        Given an initial belief $b_1\in\Delta(\K)$, a strategy profile $\boldsymbol{\sigma}\in\boldsymbol{\Sigma}$, and a stage $m\in\NN^*$, define the \emph{random history} before stage $m$ by $H_m \defas ( \BFA_1, S_2, \ldots, \BFA_{m-1}, S_m )$, which takes values in $\H_m$.
        The \emph{random infinite history} is defined by $H_\infty\defas\left(\BFA_1,S_2,\BFA_2,S_3,\ldots\right)$, which takes values in $\H_\infty$.

    \paragraph{Admissibility}
        Given an initial belief $b_1\in\Delta(\K)$ and a stage $m\in\NN^*$, define the set of admissible histories from $b_1$ by 
        \[
            \H_m(b_1) \defas \left\{ h_m\in\H_m \givenm \exists \boldsymbol{\sigma} \in \boldsymbol{\Sigma} \quad \text{such that} \quad \PP_{\boldsymbol{\sigma}}^{b_1} (H_m=h_m) > 0 \right\}.
        \]
        The set of all admissible histories from $b_1$ is defined by $\H(b_1)\defas\bigcup_{m\in\NN^*}\H_m(b_1)$.
        Given a belief $b\in\Delta(\K)$ and an action profile $\BFa\in\BFCA$, the probability of observing the signal $s\in\S$ is $p(s\given b,\BFa) \defas \sum_{k,k'\in\K} p(k',s\given k,\BFa)b(k)$.
        The set of admissible signals is defined by $\S(b,\BFa)\defas\left\{s\in\S\givenm p\left(s\given b,\BFa\right)>0\right\}$.

    \paragraph{Belief}
        Given a belief $b\in\Delta(\K)$, an action profile $\BFa\in\BFCA$, and a signal $s\in\S(b,\BFa)$, the belief update is defined by
        \begin{equation}
            \psi(b,\BFa,s)(k')\defas\dfrac{\sum\limits_{k\in\K}p(k',s\given k,\BFa)b(k)}{p(s\given b,\BFa)}.
            \label{Equation: Belief update}
        \end{equation}
        The set of successor beliefs is defined by $\Succ(b,\BFa)\defas\left\{\psi(b,\BFa,s)\givenm s\in\S(b,\BFa)\right\}$.
        Given an initial belief $b_1\in\Delta(\K)$ and a history $h_m\in\H_m(b_1)$, Bayes' rule and an induction on $m$ show that the conditional distribution $\PP_{\bs}^{b_1}(K_m=\cdot\given H_m=h_m)$ is the same for every strategy profile $\bs\in\boldsymbol{\Sigma}$ satisfying $\PP_{\bs}^{b_1}(H_m=h_m)>0$.
        The belief $b_{h_m}^{b_1}$ after observing $h_m$ is defined as this distribution, and it satisfies $b_\emptyset^{b_1}=b_1$ and $b_{h_m\times(\BFa,s)}^{b_1}=\psi\left(b_{h_m}^{b_1},\BFa,s\right)$ for every history $h_m\times(\BFa,s)\in\H(b_1)$.
        Given a strategy profile $\bs\in\boldsymbol{\Sigma}$, the random belief at stage $m\in\NN^*$ is defined by $B_m^{b_1}\defas b_{H_m}^{b_1}$.

    \paragraph{Payoff}
        Given an initial belief $b_1\in\Delta(\K)$ and a strategy profile $\bs\in\boldsymbol{\Sigma}$, the payoff of Player $i\in\I$ is defined by
        \[
            u_i(b_1,\boldsymbol\sigma) \defas \EE^{b_1}_{\boldsymbol\sigma}\left(f_i\right).
        \]
        Given $\play=(k_m,\BFa_m,s_{m+1})_{m\in \NN^*}\in\Plays$, the \emph{shift} $\theta\colon\Plays\to\Plays$ is defined by $\theta\left(\left(k_m,\BFa_m,s_{m+1}\right)_{m\in \NN^*}\right) \defas\left(k_{m+1},\BFa_{m+1},s_{m+2}\right)_{m\in \NN^*}$.
        A \emph{payoff function} $f$ is \emph{prefix-independent} if, for every $\play\in\Plays$,
        \begin{equation}
            \label{Equation: prefix independence}
            f\left(\theta(\play)\right)=f(\play).
        \end{equation}
        Given an initial belief $b_1\in\Delta(\K)$, strategy profile $\bs\in\boldsymbol{\Sigma}$, Player $i\in\I$, and history $h_m\in\H_m$ with $m\in\NN^*$ such that $\PP_{\bs}^{b_1}(H_m=h_m)>0$, we have
        \begin{equation*}
            u_i\left(b_{h_m}^{b_1},\bs[h_m]\right)=\EE_{\bs}^{b_1}\left(f_i\circ\theta^{m-1}\givenm H_m=h_m\right).
        \end{equation*}
        Moreover, if the payoff function $f_i$ of Player $i\in\I$ is prefix-independent, then
        \begin{equation}
            u_i\left(b_{h_m}^{b_1},\bs[h_m]\right)=\EE_{\bs}^{b_1}\left(f_i\givenm H_m=h_m\right).
            \label{Equation: Continuation payoff}
        \end{equation}

\subsection{Equilibrium Concepts}\label{Subsection: Equilibrium Concepts}

    This subsection first defines Nash equilibria and consistent Nash equilibria.
    We then compare these two concepts and motivate the study of consistent Nash equilibria with an example.

    \begin{Definition}[Nash equilibrium]
        \label{Definition: Nash equilibrium}
        Given $\eps\ge 0$ and an initial belief $b_1\in\Delta(\K)$, a strategy profile $\boldsymbol{\sigma}\in\boldsymbol{\Sigma}$ is an \emph{$\eps$-Nash equilibrium of $\Gamma(b_1)$} if, for every Player $i\in\I$ and strategy $\sigma_i'\in\Sigma_i$,
        \begin{equation}
            \label{Equation: Nash equilibrium}
            u_i(b_1,\sigma_i',\boldsymbol\sigma_{-i})\le u_i(b_1,\boldsymbol\sigma)+\eps.
        \end{equation}
        An exact Nash equilibrium is a $0$-Nash equilibrium.
    \end{Definition}

    Following \citet{lehrer1998epsilon}, we require each player to play an $\eps$-best response after every history reached with positive probability, with continuation payoffs obtained by conditioning the original payoff functions on the observed history.

    \begin{Definition}[Consistent Nash equilibrium]
        \label{Definition: Consistent Nash equilibrium}
        Given $\eps\ge0$ and an initial belief $b_1\in\Delta(\K)$, a strategy profile $\bs\in\boldsymbol{\Sigma}$ is an \emph{$\eps$-consistent Nash equilibrium} of $\Gamma(b_1)$ if, for every Player $i\in\I$, history $h_m\in\H_m$ with $m\in\NN^*$ such that $\PP_{\bs}^{b_1}(H_m=h_m)>0$, and strategy $\sigma_i'\in\Sigma_i$ such that $\sigma_i'(h)=\sigma_i(h)$ for every history $h\in\H\setminus\left(h_m\times\H\right)$,
        \begin{equation}
            \EE_{\sigma_i',\bs_{-i}}^{b_1}\left(f_i\givenm H_m=h_m\right)\le\EE_{\bs}^{b_1}\left(f_i\givenm H_m=h_m\right)+\eps.
            \label{Equation: Consistent Nash equilibrium}
        \end{equation}
        An exact consistent Nash equilibrium is a $0$-consistent Nash equilibrium.
        An $\eps$-consistent Nash equilibrium $\bs$ is \emph{pure on the path} if $\sigma_i(h_m)$ is a Dirac measure for every Player $i\in\I$ and every history $h_m\in\H_m$ with $m\in\NN^*$ such that $\PP_{\bs}^{b_1}(H_m=h_m)>0$.
    \end{Definition}

    Consider an initial belief $b_1\in\Delta(\K)$ and $\eps\ge0$.
    If all payoff functions are prefix-independent, then a strategy profile $\bs\in\boldsymbol{\Sigma}$ is an $\eps$-consistent Nash equilibrium of $\Gamma(b_1)$ if and only if, for every Player $i\in\I$, history $h_m\in\H_m$ with $m\in\NN^*$ such that $\PP_{\bs}^{b_1}(H_m=h_m)>0$, and strategy $\widetilde\sigma_i\in\Sigma_i$,
    \begin{equation}
        u_i\left(b_{h_m}^{b_1},\widetilde\sigma_i,\bs_{-i}[h_m]\right)\le u_i\left(b_{h_m}^{b_1},\bs[h_m]\right)+\eps.
        \label{Equation: Consistent Nash equilibrium under prefix independence}
    \end{equation}
    Indeed, consider Player $i$ and history $h_m$, and a strategy $\sigma_i'$ as in~\Cref{Definition: Consistent Nash equilibrium}.
    Since the strategy profiles $\left(\sigma_i',\bs_{-i}\right)$ and $\bs$ both give positive probability to $h_m$, applying~\eqref{Equation: Continuation payoff} to them shows that~\eqref{Equation: Consistent Nash equilibrium} for $\sigma_i'$ is equivalent to~\eqref{Equation: Consistent Nash equilibrium under prefix independence} for $\widetilde\sigma_i=\sigma_i'[h_m]\in\Sigma_i$.
    Conversely, every strategy $\widetilde\sigma_i\in\Sigma_i$ is the $h_m$-continuation of the strategy that selects $\widetilde\sigma_i(h)$ at every history $h_m\times h$ with $h\in\H$ and coincides with $\sigma_i$ on $\H\setminus\left(h_m\times\H\right)$.


    \paragraph{Relation to Nash equilibria}
        We now study when the two concepts coincide for $\eps\ge0$.
        We start from games with a single interaction, that is, one-shot games.
        Because the players select actions only once, the two equilibrium concepts coincide for every $\eps\ge0$.
        Moving to repeated interactions, the next proposition shows that the two concepts still coincide for exact equilibria with Borel payoffs.
        However, they need not coincide for approximate equilibria, even with Borel prefix-independent payoffs.

        \begin{Proposition}
            \label{Proposition: Nash versus consistent Nash equilibria}
            \text{}
            \vspace{0.2cm}

            \begin{enumerate}
                \item
                    For every MPOSG with Borel payoffs $\Gamma$, initial belief $b_1\in\Delta(\K)$, and $\eps\ge0$, every $\eps$-consistent Nash equilibrium of $\Gamma(b_1)$ is an $\eps$-Nash equilibrium of $\Gamma(b_1)$.

                \item
                    For every MPOSG with Borel payoffs $\Gamma$ and initial belief $b_1\in\Delta(\K)$, a strategy profile is an exact Nash equilibrium of $\Gamma(b_1)$ if and only if it is an exact consistent Nash equilibrium of $\Gamma(b_1)$.

                \item
                    For every $\eps\in(0,1)$, there exist an MPOSG with Borel prefix-independent payoffs $\Gamma$ and an initial belief $b_1\in\Delta(\K)$ such that $\Gamma(b_1)$ admits an $\eps$-Nash equilibrium that is not an $\eps$-consistent Nash equilibrium.
            \end{enumerate}

        \end{Proposition}

        We prove \Cref{Proposition: Nash versus consistent Nash equilibria} in \Cref{Appendix: Nash versus consistent Nash equilibria}; see \Cref{Table: Nash versus consistent Nash equilibria} for a summary table.

        \begin{table}[ht]
            \centering
            \small
            \begin{tabular}{lcc}
                \toprule
                & Exact equilibria & Approximate equilibria\\
                \midrule
                One-shot games & Equivalent & Equivalent\\
                MPOSGs with Borel prefix-independent payoffs & Equivalent & Not equivalent\\
                MPOSGs with Borel payoffs & Equivalent & Not equivalent\\
                \bottomrule
            \end{tabular}
            \caption{Comparison of $\eps$-Nash equilibria and $\eps$-consistent Nash equilibria for $\eps\in [0,1)$.}
            \label{Table: Nash versus consistent Nash equilibria}
        \end{table}

    \paragraph{Motivation}
        We motivate the study of $\eps$-consistent Nash equilibria with the following example, inspired by \citet{morris2004coordination}.

        \begin{Example}
            We consider two banks that have each lent one dollar to a firm.
            Either both banks are repaid in full or the firm is in financial distress.
            In the latter case, the banks decide simultaneously whether to renew their loans or demand repayment.
            Both banks recover more by renewing together than by both demanding repayment, but each recovers even more by demanding repayment while the other renews.
            An $\eps$-Nash equilibrium only requires that the expected gain of each bank from changing its decision be at most $\eps$ at the first stage.
            Because financial distress occurs with small probability, an agreement to renew both loans can be an $\eps$-Nash equilibrium even if each bank gains more than $\eps$ by demanding repayment once the firm is in distress.
            However, an $\eps$-consistent Nash equilibrium also requires this gain to be at most $\eps$ in that event, thereby ruling out such an agreement.

            We model this situation as an MSG in which financial distress occurs with probability $\eta\in(0,1)$.
            Consider $\Gamma=\left(\I,\K,(\A_i)_{i\in\I},p,(f_i)_{i\in\I}\right)$, where $\I=\{1,2\}$, $\K=\{k_0,k_d,z_n\}\cup\left\{z_{\BFa}\givenm\BFa\in\{r,d\}^2\right\}$, and $\A_1=\A_2=\{r,d\}$, with initial belief $\delta_{k_0}$.
            The actions $r$ and $d$ mean renewing the loan and demanding repayment, respectively.
            The transition function is defined by, for every action profile $\BFa\in\BFCA$,
            \[
                p\left(k_d\given k_0,\BFa\right)\defas\eta,
                \qquad
                p\left(z_n\given k_0,\BFa\right)\defas1-\eta,
                \qquad
                p\left(z_{\BFa}\given k_d,\BFa\right)\defas1,
            \]
            and $p\left(z\given z,\BFa\right)\defas1$ for every state $z\in\K\setminus\{k_0,k_d\}$.
            Intuitively, the state $k_d$ represents financial distress and the state $z_n$ represents full repayment of both banks.
            The recoveries of the banks are $(0,0)$ at $k_0$ and $k_d$, $(1,1)$ at $z_n$, and are given at $z_{\BFa}$ by
            \[
                \renewcommand{\arraystretch}{1.3}
                \begin{array}{c|cc}
                    & r           & d           \\
                    \hline
                    r & (0.80,0.80) & (0,1)       \\
                    d & (1,0)       & (0.50,0.50)
                \end{array}
            \]
            with bank~$1$ choosing the row and bank~$2$ choosing the column.
            The payoff function of each bank $i\in\I$ is defined by, for every play $\play\in\Plays$,
            \[
                f_i(\play)\defas\liminf_{m'\to\infty}\frac{1}{m'}\sum_{m=1}^{m'}r_i(k_m)
            \]  
            where $r_i(k)$ is the recovery of bank $i$ at state $k$.
            Because the play is absorbed by stage $3$, the payoff of each bank equals its recovery.
            Consider the pure strategy profile $\bs\in\boldsymbol{\Sigma}^\Pure$ in which both banks select $r$ at every history.

            We first show that $\bs$ is an $\eps$-Nash equilibrium of $\Gamma(\delta_{k_0})$ if and only if $\eps\ge0.20\eta$.
            If one bank follows $\bs$, the other receives one dollar by demanding repayment once the firm is in distress.
            Since each bank recovers one dollar with probability $1-\eta$ and $0.80$ with probability $\eta$ under $\bs$, we deduce that the maximal gain of each bank $i\in\I$ at the first stage is
            \[
                \max_{\sigma_i'\in\Sigma_i}u_i\left(\delta_{k_0},\sigma_i',\bs_{-i}\right)-u_i\left(\delta_{k_0},\bs\right)=1-\left((1-\eta)+0.80\eta\right)=0.20\eta.
            \]

            We now show that $\bs$ is an $\eps$-consistent Nash equilibrium of $\Gamma(\delta_{k_0})$ if and only if $\eps\ge0.20$.
            Consider the history $h_2\defas\left((r,r),k_d\right)\in\H_2$ with $\PP_{\bs}^{\delta_{k_0}}(H_2=h_2)=\eta>0$ and $b_{h_2}^{\delta_{k_0}}=\delta_{k_d}$.
            Since both banks recover $0.80$ under $\bs[h_2]$, we deduce as above that the maximal gain of each bank $i\in\I$ after $h_2$ is
            \[
                \max_{\sigma_i'\in\Sigma_i}u_i\left(\delta_{k_d},\sigma_i',\bs_{-i}[h_2]\right)-u_i\left(\delta_{k_d},\bs[h_2]\right)=1-0.80=0.20.
            \]
            At every other history that occurs with positive probability under $\bs$, the maximal gain of each bank is either $0.20\eta$ at the first stage or zero after absorption.
            Therefore, for every $\eps\in[0.20\eta,0.20)$, the strategy profile $\bs$ is an $\eps$-Nash equilibrium but not an $\eps$-consistent Nash equilibrium of $\Gamma(\delta_{k_0})$.
        \end{Example}

    \paragraph{Assumption}
        Unless explicitly stated otherwise, we assume for the remainder of the paper that the payoff function $f_i$ is prefix-independent for every Player $i\in\I$.
        Therefore, we now simply write Borel payoff functions instead of Borel prefix-independent payoff functions.

\section{Main Contributions}\label{Section: Class Description and Main Results}
    
In this section, we introduce the class of weakly communicating MPOSGs and the main contributions of this paper.

\subsection{Weakly Communicating MPOSGs}
\label{Subsection: Weakly communicating MPOSG}

    The class of \emph{weakly communicating MPOSGs} builds on the notion of dominions, introduced by \citet{jurdzinski2008deterministic} for parity games and studied in stochastic games by~\citet{hochart2019accretive} and \citet{akian2020game}.
    We extend this notion to multiplayer games with partial observation by defining dominions as closed sets of beliefs.

    \needspace{6\baselineskip}
    \begin{Definition}[Dominion]
        \label{Definition: Dominions}
        Consider a Player~$i\in\I$.
        \begin{itemize}
            \item
                A nonempty closed set $\C_i\subseteq\Delta(\K)$ is a \emph{dominion of Player~$i$} if
                \begin{equation}
                    \forall b\in\C_i,\quad \exists a_i\in\A_i,\quad \forall\BFa_{-i}\in\BFCA_{-i},\qquad \Succ(b,(a_i,\BFa_{-i}))\subseteq\C_i.
                    \label{Equation: Player-dominion}
                \end{equation}
                The set of dominions of Player~$i$ is denoted by $\mathfrak{C}_i$.

            \item
                A nonempty closed set $\D_{-i}\subseteq\Delta(\K)$ is a \emph{dominion of the opponents of Player~$i$} if
                \begin{equation}
                    \forall b\in\D_{-i},\quad \exists\BFa_{-i}\in\BFCA_{-i},\quad \forall a_i\in\A_i,\qquad \Succ(b,(a_i,\BFa_{-i}))\subseteq\D_{-i}.
                    \label{Equation: Opponents-dominion}
                \end{equation}
                The set of dominions of the opponents of Player~$i$ is denoted by $\mathfrak{D}_{-i}$.
        \end{itemize}
    \end{Definition}
    \noindent Intuitively, Player~$i$ can keep the belief in $\C_i$ regardless of the opponents' actions, whereas their opponents can keep the belief in $\D_{-i}$ regardless of Player~$i$'s action.

    \medskip

    We define the general class of \emph{weakly communicating MPOSGs} as follows.

    \begin{Definition}[Weakly Communicating MPOSG]
        \label{Definition: Weakly Communicating MPOSG}
        An MPOSG $\Gamma$ is weakly communicating if
        \begin{equation}
            \forall i\in\I,\quad \forall \C_i\in\mathfrak{C}_i,\quad \forall \D_{-i}\in\mathfrak{D}_{-i}, \qquad\C_i\cap\D_{-i}\ne\emptyset.
            \label{Equation: SI}
        \end{equation}
    \end{Definition}

    The next theorem establishes the main result for weakly communicating MPOSGs.

    \begin{Theorem}
        \label{Theorem: Weakly Communicating MPOSG has approx-NE}
        For every weakly communicating MPOSG $\Gamma$ with Borel prefix-independent payoffs, initial belief $b_1\in\Delta(\K)$, and $\eps>0$, $\Gamma(b_1)$ admits an $\eps$-consistent Nash equilibrium that is pure on the path.
    \end{Theorem}

    We next illustrate with an example how weak communication arises in economic settings.

    \begin{Example}
        We revisit the fishery example of \citet[Section~5.3]{yamamoto2019stochastic} as follows.
        We consider finitely many fishermen who exploit a common fish stock in a gulf.
        At every stage, the fishermen decide simultaneously whether to fish.
        Each fisherman who fishes catches at most two fish and the total catch cannot exceed the stock.
        Nature then adds one fish, removes one fish, or leaves the stock unchanged, each with positive probability whenever the gulf is not empty.
        The fishermen observe the catch of every fisherman and whether the gulf is empty, but do not observe the stock otherwise.

        Formally, we model this situation as an MPOSG, where $\I$ is the set of fishermen, $\K=[0\until\overline{k}]$ with $\overline{k}\ge2$ is the set of states, $\A_i=\{f,n\}$ is the set of actions of every fisherman $i\in\I$, with $f$ and $n$ meaning fishing and not fishing, respectively, and $\S=[0\until2]^{\I}\times\{0,1\}$ is the set of signals, whose last component indicates whether the gulf is empty.
        The payoff functions are arbitrary.

        Regardless of the strategies of the fishermen and of the initial belief, the belief $\delta_0$ is reached within $\overline{k}$ stages with positive probability.
        Therefore, for every dominion of a fisherman or of their opponents, the belief reaches $\delta_0$ while it is kept in this dominion.
        We deduce that every dominion contains $\delta_0$, which proves~\eqref{Equation: SI}.
    \end{Example}

\subsection{Subclasses of Weakly Communicating MPOSGs}
\label{Subsection: Classes of Weakly Communicating MPOSGs}

    This subsection shows that the class of weakly communicating MPOSGs includes well-studied models from the literature.

    \paragraph{Weakly Communicating MDPs}
        An MDP is an MPOSG with a single player and full information.
        Given states $k,k'\in\K$, a set $\C\subseteq\K$, and an action $a\in\A$, the probabilities of moving from $k$ to $k'$ and to $\C$ are
        \[
            p\left(k'\givenm k,a\right)\defas\sum_{s\in\S}p\left(k',s\givenm k,a\right)
            \qquad\text{and}\qquad
            p\left(\C\givenm k,a\right)\defas\sum_{k''\in\C}p\left(k''\givenm k,a\right).
        \]
        \begin{Definition}[Weakly Communicating MDP]
            \label{Definition: Weakly Communicating MDP}
            Following \citet[Section~8.3]{puterman1994}, an MDP is \emph{weakly communicating} if there exists a nonempty set $\overline{\K}\subseteq\K$ such that
            \begin{align}
                &\forall k\in\overline{\K},\quad \forall a\in\A, &&p\left(\overline{\K}\givenm k,a\right)=1,\label{Equation: Closedness}\\
                &\forall k,k'\in\overline{\K},\quad \exists\sigma\in\Sigma^\PBS,\quad \exists m\in\NN^*, &&\PP_{\sigma}^{\delta_k}\left(K_m=k'\right)>0,\label{Equation: Accessibility}\\
                &\forall k\in\K,\quad \forall k'\in\K\setminus\overline{\K},\quad \forall\sigma\in\Sigma, &&\PP_{\sigma}^{\delta_k}\left(K_m=k'\text{ for infinitely many }m\in\NN^*\right)=0.\label{Equation: Transience}
            \end{align}
        \end{Definition}

        \begin{Proposition}
            \label{Proposition: Weakly communicating MDP}
            Every weakly communicating MDP in Puterman's sense satisfies~\eqref{Equation: SI}.
        \end{Proposition}

        The proof of \Cref{Proposition: Weakly communicating MDP} is deferred to \Cref{Appendix: Weakly communicating MDP}.

    \paragraph{Unichain MPOSGs}
        The following definition introduces the notion of unichain MPOSGs, which generalizes the concept of unichain MDPs to the multiplayer setting with partial observation.

        \begin{Definition}[Unichain MPOSG]
            \label{Definition: Unichain MPOSG}
            An MPOSG $\Gamma$ is \emph{belief-stationary unichain} (resp., \emph{history-dependent unichain}) if, for every strategy profile $\bs\in\boldsymbol{\Sigma}^\PBS$ (resp., $\bs\in\boldsymbol{\Sigma}^\Pure$), there exists a belief $\overline{b}\in\Delta(\K)$ such that, for every initial belief $b\in\Delta(\K)$ and $\eps>0$,
            \begin{equation}
                \PP_{\bs}^{b}\left(\exists m\in\NN^*:\left\|B_m^b-\overline{b}\right\|_1\le\eps\right)>0.
                \label{Equation: Unichain condition}
            \end{equation}
        \end{Definition}

        \begin{Proposition}
            \label{Proposition: Unichain MPOSG}
            Every belief-stationary (resp., history-dependent) unichain MPOSG is weakly communicating.
        \end{Proposition}

        The proof of \Cref{Proposition: Unichain MPOSG} is deferred to \Cref{Appendix: Unichain MPOSG}.

        \text{}

        We next show that unichain MPOSGs form a strict subclass of weakly communicating MPOSGs.

        \begin{Example}
            \label{Example: WC but not unichain}
            Consider the blind MPOSG $\Gamma=\left(\I,\K,(\A_i)_{i\in\I},\S,p,(f_i)_{i\in\I}\right)$, where $\I=\{1,2\}$, $\K=\{0,1\}$, $\S=\{s\}$, $\A_1=\A_2=\{0,1\}$, and the payoff functions $f_1$ and $f_2$ are arbitrary.
            The transition function is defined by, for every $k,k'\in\K$ and $\BFa\in\BFCA$,
            \[
                p(k',s\given k,\BFa)\defas
                \begin{cases}
                    \ind_{\{k'=k\}} & \text{if }\BFa=(0,0),\\
                    1/2 & \text{otherwise}.
                \end{cases}
            \]
            Then, for every belief $b\in\Delta(\K)$ and action profile $\BFa\in\BFCA$,
            \[
                \psi(b,\BFa,s)=
                \begin{cases}
                    b & \text{if }\BFa=(0,0),\\
                    b^* & \text{otherwise},
                \end{cases}
            \]
            where $b^*\defas\frac{1}{2}\delta_0+\frac{1}{2}\delta_1$.

            We first show that $\Gamma$ is weakly communicating.
            Consider a Player $i\in\I$, dominions $\C_i\in\mathfrak{C}_i$ and $\D_{-i}\in\mathfrak{D}_{-i}$.
            Fix beliefs $b\in\C_i$ and $\widetilde{b}\in\D_{-i}$.
            By~\eqref{Equation: Player-dominion} and~\eqref{Equation: Opponents-dominion}, there exist an action $a_i\in\A_i$ and an action profile $\BFa_{-i}\in\BFCA_{-i}$ such that, for every $a_i'\in\A_i$ and $\BFa_{-i}'\in\BFCA_{-i}$, $\Succ\left(b,(a_i,\BFa_{-i}')\right)\subseteq\C_i$ and $\Succ\left(\widetilde{b},(a_i',\BFa_{-i})\right)\subseteq\D_{-i}$.
            Taking $1$ for $\BFa_{-i}'$ and $1$ for $a_i'$, the action profiles $(a_i,1)$ and $(1,\BFa_{-i})$ differ from $(0,0)$.
            Therefore, we have that $\Succ\left(b,(a_i,1)\right)=\Succ\left(\widetilde{b},(1,\BFa_{-i})\right)=\{b^*\}$.
            We deduce that $b^*\in\C_i\cap\D_{-i}$, which proves~\eqref{Equation: SI}.

            We now show that $\Gamma$ is neither belief-stationary unichain nor history-dependent unichain.
            By \Cref{Definition: Unichain MPOSG}, it suffices to find a strategy profile $\bs\in\boldsymbol{\Sigma}^\PBS$ (resp., $\bs\in\boldsymbol{\Sigma}^\Pure$) under which no belief $\overline{b}\in\Delta(\K)$ satisfies~\eqref{Equation: Unichain condition}.
            Consider the strategy profile $\bs\in\boldsymbol{\Sigma}^\PBS$ (resp., $\bs\in\boldsymbol{\Sigma}^\Pure$) that selects the action profile $(0,0)$ at every belief (resp., history).
            Then, for every initial belief $b\in\Delta(\K)$ and stage $m\in\NN^*$,
            \[
                \PP_{\bs}^{b}\left(B_m^b=b\right)=1.
            \]
            Fix a belief $\overline{b}\in\Delta(\K)$.
            Consider an initial belief $b\in\Delta(\K)$ such that $\left\|b-\overline{b}\right\|_1>0$ and define $\eps\defas\left\|b-\overline{b}\right\|_1/2$.
            Then, we have that
            \begin{align*}
                \PP_{\bs}^{b}\left(\exists m\in\NN^*:\left\|B_m^b-\overline{b}\right\|_1\le\eps\right)
                    &\le\sum_{m\in\NN^*}\PP_{\bs}^{b}\left(\left\|B_m^b-\overline{b}\right\|_1\le\eps\right)\\
                    &=\sum_{m\in\NN^*}\PP_{\bs}^{b}\left(\left\|b-\overline{b}\right\|_1\le\eps\right)
                        &&\left(\PP_{\bs}^{b}\left(B_m^b=b\right)=1\right)\\
                    &=0
                        &&\left(\left\|b-\overline{b}\right\|_1=2\eps>\eps\right).
            \end{align*}
            Therefore, $\overline{b}$ does not satisfy~\eqref{Equation: Unichain condition}.
            Since $\overline{b}$ is arbitrary, no belief satisfies~\eqref{Equation: Unichain condition} under $\bs$ and thus $\Gamma$ is neither belief-stationary unichain nor history-dependent unichain.
        \end{Example}

\subsection{Tightness of the Result}
\label{Subsection: Tightness of the result}

    This subsection shows that the conditions of \Cref{Theorem: Weakly Communicating MPOSG has approx-NE} cannot be dropped and that its conclusion cannot be strengthened to exact or pure equilibria.

    \paragraph{Exact equilibrium}
        By~\citet[Section~2.3]{ashkenazi2022existence}, weakly communicating MDPs need not admit an exact Nash equilibrium.
        By~\Cref{Proposition: Weakly communicating MDP}, weakly communicating MDPs form a subclass of weakly communicating MPOSGs.
        By~\Cref{Proposition: Nash versus consistent Nash equilibria}, we deduce that weakly communicating MPOSGs need not admit an exact consistent Nash equilibrium.

    \paragraph{Impossibility}
        The following example shows that MPOSGs need not admit an $\eps$-consistent Nash equilibrium that is pure on the path in general.

        \begin{Example}
            \label{Example: impossibility}
            Consider the blind MPOSG $\Gamma=\left(\I,\K,(\A_i)_{i\in\I},\S,p,(f_i)_{i\in\I}\right)$, where $\I=\{1,2\}$, $\K=\{q_0,q_1,q_2\}$, $\S=\{s\}$, $\A_1=\A_2=\{0,1\}$ with initial belief $\delta_{q_0}$.
            The transition function is defined by, for every action profile $\BFa=(a_1,a_2)\in\BFCA$,
            \[
                p(q_1,s\given q_0,\BFa)\defas\ind_{\{a_1=a_2\}},
                \qquad
                p(q_2,s\given q_0,\BFa)\defas\ind_{\{a_1\neq a_2\}},
                \qquad
                p(q_j,s\given q_j,\BFa)\defas1\quad(j=1,2).
            \]
            The payoff functions are defined by, for every Player $i\in\I$ and play $\play=\left(k_m,\BFa_m,s\right)_{m\in \NN^*}\in\Plays$,
            \[
                f_i(\play)\defas\liminf_{n\to\infty}\frac{1}{n}\sum_{m=1}^{n}\ind_{\{k_m=q_i\}}.
            \]

            We show that $\Gamma\left(\delta_{q_0}\right)$ admits no $\eps$-consistent Nash equilibrium that is pure on the path for every $\eps\in[0,1)$.
            Because $q_1$ and $q_2$ are absorbing, every strategy profile playing pure actions at the first stage yields the payoffs $(1,0)$ if these actions coincide and $(0,1)$ otherwise.
            Fix $\eps\in[0,1)$ and a strategy profile $\bs\in\boldsymbol{\Sigma}$ such that $\sigma_i(h_m)$ is a Dirac measure for every Player $i\in\I$ and every history $h_m\in\H_m$ with $m\in\NN^*$ satisfying $\PP_{\bs}^{\delta_{q_0}}(H_m=h_m)>0$.
            Therefore, there exists a Player $i\in\I$ such that $u_i\left(\delta_{q_0},\bs\right)=0$.
            Consider a strategy $\sigma_i'\in\Sigma_i$ that plays the opposite action to $\sigma_i$ at the first stage.
            We deduce that
            \[
                u_i\left(\delta_{q_0},\sigma_i',\bs_{-i}\right) = 1 > \eps = u_i\left(\delta_{q_0},\bs\right) + \eps.
            \]
            Therefore, $\bs$ is not an $\eps$-Nash equilibrium of $\Gamma\left(\delta_{q_0}\right)$.
            By \Cref{Proposition: Nash versus consistent Nash equilibria}, $\bs$ is not an $\eps$-consistent Nash equilibrium.
            The result follows since $\eps\in[0,1)$ and $\bs$ were arbitrary.
        \end{Example}

    \paragraph{Pure strategy}
        \Cref{Theorem: Weakly Communicating MPOSG has approx-NE} only requires the equilibrium to be pure on the path.
        The following example shows that purity on the path cannot be replaced by purity, even for weakly communicating blind MPOSGs.

        \begin{Example}
            \label{Example: Purity off the path}
            Consider the blind MPOSG $\Gamma=\left(\I,\K,(\A_i)_{i\in\I},\S,p,(f_i)_{i\in\I}\right)$, where $\I=\{1,2\}$, $\K=\{k\}$, $\S=\{s\}$, $\A_1=\A_2=\{0,1\}$, and $p(k,s\given k,\BFa)\defas1$ for every $\BFa\in\BFCA$.
            Because $\Delta(\K)=\{\delta_k\}$, $\Gamma$ is weakly communicating.
            The payoff functions are defined by $f_1(\play)\defas\liminf_{n\to\infty}\frac{1}{n}\sum_{m=1}^{n}\ind_{\{a_{m,1}=a_{m,2}\}}$ and $f_2(\play)\defas\liminf_{n\to\infty}\frac{1}{n}\sum_{m=1}^{n}\ind_{\{a_{m,1}\neq a_{m,2}\}}$ for every play $\play=\left(k,\BFa_m,s\right)_{m\in \NN^*}\in\Plays$.

            We show that $\Gamma(\delta_k)$ admits no $\eps$-consistent Nash equilibrium that is pure at every history for every $\eps\in[0,1/2)$.
            Fix $\eps\in[0,1/2)$ and a pure strategy profile $\bs\in\boldsymbol{\Sigma}^\Pure$.
            Since $f_1(\play)+f_2(\play)\le1$ for every $\play\in\Plays$, we deduce that $u_1(\delta_k,\bs)+u_2(\delta_k,\bs)\le1$.
            Therefore, there exists a Player $i\in\I$ such that $u_i(\delta_k,\bs)\le\left(u_1(\delta_k,\bs)+u_2(\delta_k,\bs)\right)/2\le1/2$.
            If $i=1$ (resp., $i=2$), consider the pure strategy $\sigma_i'\in\Sigma_i^\Pure$ that plays the action $\sigma_2(h)$ (resp., $1-\sigma_1(h)$) at every history $h\in\H$.
            By construction, we get that Player $i$ obtains a stage reward of $1$ under $(\sigma_i',\bs_{-i})$.
            We deduce that
            \[
                u_i\left(\delta_k,\sigma_i',\bs_{-i}\right)=1>\frac12+\eps\ge u_i\left(\delta_k,\bs\right)+\eps.
            \]
            Therefore, the strategy profile $\bs$ is not an $\eps$-Nash equilibrium of $\Gamma(\delta_k)$.
            By \Cref{Proposition: Nash versus consistent Nash equilibria}, the strategy profile $\bs$ is not an $\eps$-consistent Nash equilibrium.
            Since $\eps\in[0,1/2)$ and $\bs$ were arbitrary, we deduce that the result follows.
        \end{Example}

    \paragraph{Prefix independence}
        The next example shows that weakly communicating MPOSGs without prefix independence need not admit an approximate consistent Nash equilibrium that is pure on the path in general, even for blind MPOSGs with two players.

        \begin{Example}
            \label{Example: Necessity of prefix independence}
            Consider the blind MPOSG $\Gamma=\left(\I,\K,(\A_i)_{i\in\I},\S,p,(f_i)_{i\in\I}\right)$, where $\I=\{1,2\}$, $\K=\{k\}$, $\S=\{s\}$, $\A_1=\A_2=\{0,1\}$, and $p(k,s\given k,\BFa)\defas1$ for every $\BFa\in\BFCA$.
            Because $\Delta(\K)=\{\delta_k\}$, $\Gamma$ is weakly communicating.
            The payoff functions are defined by $f_1(\play)\defas\ind_{\{a_{1,1}=a_{1,2}\}}$ and $f_2(\play)\defas\ind_{\{a_{1,1}\neq a_{1,2}\}}$ for every play $\play=\left(k,\BFa_m,s\right)_{m\in \NN^*}\in\Plays$.
            The payoff functions are not prefix-independent since they depend only on the action profile selected at the first stage.
            
            We show that $\Gamma(\delta_k)$ admits no $\eps$-consistent Nash equilibrium that is pure on the path for any $\eps\in[0,1)$.
            Every strategy profile playing pure actions at the first stage yields the payoffs $(1,0)$ if these actions coincide and $(0,1)$ otherwise.
            Fix $\eps\in[0,1)$ and a strategy profile $\bs\in\boldsymbol{\Sigma}$ such that $\sigma_i(h_m)$ is a Dirac measure for every Player $i\in\I$ and every history $h_m\in\H_m$ with $m\in\NN^*$ satisfying $\PP_{\bs}^{\delta_k}(H_m=h_m)>0$.
            Therefore, there exists a Player $i\in\I$ such that $u_i(\delta_k,\bs)=0$.
            Consider a strategy $\sigma_i'\in\Sigma_i$ that plays the opposite action to $\sigma_i$ at the first stage.
            We deduce that
            \[
                u_i\left(\delta_k,\sigma_i',\bs_{-i}\right)=1>\eps=u_i\left(\delta_k,\bs\right)+\eps.
            \]
            Therefore, the strategy profile $\bs$ is not an $\eps$-Nash equilibrium of $\Gamma(\delta_k)$.
            By \Cref{Proposition: Nash versus consistent Nash equilibria}, the strategy profile $\bs$ is not an $\eps$-consistent Nash equilibrium.
            Since $\eps\in[0,1)$ and $\bs$ were arbitrary, we deduce that the result follows.
        \end{Example}

\section{Proof of Theorem~\ref{Theorem: Weakly Communicating MPOSG has approx-NE}}
\label{Section: Weakly Communicating MPOSG admits approx-NE}

In this section, we prove~\Cref{Theorem: Weakly Communicating MPOSG has approx-NE}, i.e., every weakly communicating MPOSG with Borel prefix-independent payoffs admits an $\eps$-consistent Nash equilibrium that is pure on the path.

\paragraph{Proof outline}
    The proof of~\Cref{Theorem: Weakly Communicating MPOSG has approx-NE} proceeds as follows:
    \begin{itemize}
        \item 
            \Cref{Lemma: Continuity} establishes the continuity of the payoff and the minmax value with respect to the initial belief.
        
        \item
            \Cref{Lemma: Payoff in HMSG} shows that the conditional expectation of the payoff given the infinite history is a Borel function of this history that does not depend on the strategy profile.

        \item 
            \Cref{Lemma: Reduction} shows that every MPOSG and multiplayer stochastic game over its admissible histories have the same payoffs and minmax values.
        
        \item 
            \Cref{Lemma: One-step minmax identity} establishes a dynamic programming equation for the minmax value in MPOSGs.        
        \item 
            \Cref{Lemma: Constant minmax} shows that the minmax value of every player in weakly communicating MPOSGs does not depend on the initial belief.

        \item 
            \Cref{Lemma: Pure acceptable profile} establishes the existence of a pure strategy profile that gives every player at least their minmax value minus $\eps$ after every history of positive probability.

        \item
            Finally, combining the previous lemmas yields an $\eps$-consistent Nash equilibrium that is pure on the path.

    \end{itemize}

\paragraph{Preliminaries} 
    We first introduce the main concepts that will be used throughout the proof.

    \subparagraph{History of a play}
        Given a sequence $\play=(k_1,\BFa_1,s_2,\ldots,k_m,\BFa_m,s_{m+1})\in{(\K\times\BFCA\times\S)}^m$ with $m\in\NN^*$, the history of $\play$ is the sequence $(\BFa_1,s_2,\ldots,\BFa_m,s_{m+1})\in\H_{m+1}$ obtained by removing the states from $\play$.

    \subparagraph{Mixed action}
        A \emph{mixed action} of Player $i\in\I$ is a probability distribution $x_i\in\Delta(\A_i)$, where $x_i(a_i)$ is the probability of choosing action $a_i\in\A_i$.
        The set of \emph{mixed action profiles} of the players other than Player $i$ is $\boldsymbol{\Delta}_{-i}\defas\prod_{j\in\I\setminus\{i\}}\Delta(\A_j)$.
        Under a mixed action profile $\BFx_{-i}=(x_j)_{j\in\I\setminus\{i\}}\in\boldsymbol{\Delta}_{-i}$, the players choose their actions independently and thus the probability of the action profile $\BFa_{-i}\in\BFCA_{-i}$ is $\BFx_{-i}(\BFa_{-i})\defas\prod_{j\in\I\setminus\{i\}}x_j(a_j)$.\\

        The next proposition shows that two strategy profiles that coincide along a history assign the same probability to this history.

        \begin{Proposition}
            \label{Lemma: Same weights}
            Consider an MPOSG $\Gamma$, a belief $b\in\Delta(\K)$, and two strategy profiles $\bs,\bs'\in\boldsymbol{\Sigma}$.
            Consider a sequence $\play\in{(\K\times\BFCA\times\S)}^m$ with $m\in\NN^*$ whose history is $h_{m+1}\in\H_{m+1}$.
            If $\bs(h_{m'})=\bs'(h_{m'})$ for every strict prefix $h_{m'}$ of $h_{m+1}$ such that $\PP_{\bs'}^{b}(H_{m'}=h_{m'})>0$, then
            \[
                \PP_{\bs}^{b}\left(\play\times\Plays\right)=\PP_{\bs'}^{b}\left(\play\times\Plays\right)
                \qquad\text{and}\qquad
                \PP_{\bs}^{b}\left(H_{m+1}=h_{m+1}\right)=\PP_{\bs'}^{b}\left(H_{m+1}=h_{m+1}\right).
            \]
        \end{Proposition}

        \begin{proof}[Proof of~\Cref{Lemma: Same weights}]
            Consider an MPOSG $\Gamma$, a belief $b\in\Delta(\K)$, and two strategy profiles $\bs,\bs'\in\boldsymbol{\Sigma}$.
            By definition of $\PP_{\bs}^{b}$, for every sequence $\play=(k_1,\BFa_1,s_2,\ldots,k_m,\BFa_m,s_{m+1})$ with $m\in\NN^*$,
            \begin{equation}
                \PP_{\bs}^{b}\left(\play\times\Plays\right)=\sum_{k_{m+1}\in\K}b(k_1)\prod_{m'=1}^m\left(\prod_{i\in\I}\sigma_i\left(a_{m',i}\givenm h_{m'}\right)\right)p\left(k_{m'+1},s_{m'+1}\givenm k_{m'},\BFa_{m'}\right),
                \label{Equation: Cylinder probability}
            \end{equation}
            where $h_{m'}\defas(\BFa_1,s_2,\ldots,\BFa_{m'-1},s_{m'})$ for every stage $m'\in[1\until m]$.
            The same equality holds for $\bs'$.
            Moreover, a history $h\in\H_{m+1}$ with $m\in\NN^*$ occurs exactly when the play starts with a sequence whose history is $h$.
            Therefore, the probability that $h$ occurs is obtained by summing the probability of $\play\times\Plays$ over all sequences $\play$ whose history is $h$.
                
            We begin with the first equality, i.e., $\PP_{\bs}^{b}(\play\times\Plays)=\PP_{\bs'}^{b}(\play\times\Plays)$ for every sequence $\play\in{(\K\times\BFCA\times\S)}^m$ with $m\in\NN^*$ whose history $h_{m+1}$ satisfies the assumption of the proposition.
            Consider such a sequence $\play$.
            The assumption of the proposition only requires $\bs$ and $\bs'$ to coincide at the strict prefixes of $h_{m+1}$ having positive probability under $\PP_{\bs'}^{b}$.
            Therefore, $\bs$ and $\bs'$ need not coincide at every strict prefix of $h_{m+1}$.
            If $\bs$ and $\bs'$ coincide at every strict prefix of $h_{m+1}$, then~\eqref{Equation: Cylinder probability} yields $\PP_{\bs}^{b}(\play\times\Plays)=\PP_{\bs'}^{b}(\play\times\Plays)$.
            If $\bs$ and $\bs'$ differ at some strict prefix of $h_{m+1}$, consider the shortest such prefix $h_{m'}$.
            Since $\bs(h_{m'})\neq\bs'(h_{m'})$, the assumption yields $\PP_{\bs'}^{b}(H_{m'}=h_{m'})=0$.
            Since $\bs$ and $\bs'$ coincide at every strict prefix of $h_{m'}$,~\eqref{Equation: Cylinder probability} yields $\PP_{\bs}^{b}(\play'\times\Plays)=\PP_{\bs'}^{b}(\play'\times\Plays)$ for every sequence $\play'$ whose history is $h_{m'}$.
            Summing over these sequences yields $\PP_{\bs}^{b}(H_{m'}=h_{m'})=\PP_{\bs'}^{b}(H_{m'}=h_{m'})$.
            Because $\play\times\Plays\subseteq\{H_{m'}=h_{m'}\}$, we deduce that $\PP_{\bs}^{b}(\play\times\Plays)=\PP_{\bs'}^{b}(\play\times\Plays)=0$, which proves the first equality.
            We now prove the second equality, i.e., $\PP_{\bs}^{b}(H_{m+1}=h_{m+1})=\PP_{\bs'}^{b}(H_{m+1}=h_{m+1})$.
            By assumption, the first equality holds for every sequence $\play'\in{(\K\times\BFCA\times\S)}^m$ whose history is $h_{m+1}$.
            Therefore, summing these equalities over all such sequences yields the second equality, which concludes the proof.
        \end{proof}

    \subparagraph{Minmax value}
        Given a belief $b\in\Delta(\K)$ and a Player $i\in\I$, define the \emph{minmax value} of Player $i$ in $\Gamma(b)$ by
        \begin{equation}
            v_i(b)\defas\inf_{\bs_{-i}\in\boldsymbol{\Sigma}_{-i}}\ \sup_{\sigma_i'\in\Sigma_i}u_i\left(b,\sigma_i',\bs_{-i}\right).
            \label{Equation: Minmax value}
        \end{equation}
        Given an action profile $\BFa\in\BFCA$, the \emph{expected minmax value} is defined by
        \begin{equation}
            Q_i(b,\BFa)\defas\sum_{s\in\S(b,\BFa)}p\left(s\given b,\BFa\right)v_i\left(\psi(b,\BFa,s)\right).
            \label{Equation: One-step minmax expectation}
        \end{equation}
        Given an action $a_i\in\A_i$ and a mixed action profile $\BFx_{-i}\in\boldsymbol{\Delta}_{-i}$, define
        \begin{equation}
            Q_i\left(b,\left(a_i,\BFx_{-i}\right)\right)\defas\sum_{\BFa_{-i}\in\BFCA_{-i}}\BFx_{-i}(\BFa_{-i})\,Q_i\left(b,\left(a_i,\BFa_{-i}\right)\right).
            \label{Equation: Mixed one-step minmax expectation}
        \end{equation}

    \subparagraph{Best response}
        Given an initial belief $b_1\in\Delta(\K)$, a strategy profile $\bs\in\boldsymbol{\Sigma}$, and $\eps>0$, a strategy $\sigma_i^*\in\Sigma_i$ is an \emph{$\eps$-best response of Player $i\in\I$ to $\bs_{-i}$ in $\Gamma(b_1)$} if
        \begin{equation}
            u_i\left(b_1,\sigma_i^*,\bs_{-i}\right)
            \ge\sup_{\sigma_i'\in\Sigma_i}u_i\left(b_1,\sigma_i',\bs_{-i}\right)-\eps.
            \label{Equation: Best response}
        \end{equation}
    
    \subparagraph{Deviation}
        Given an initial belief $b_1\in\Delta(\K)$, a pure strategy profile $\bs\in\boldsymbol{\Sigma}^\Pure$, and a Player $i\in\I$, an admissible history $h_{m+1}=h_m\times(\BFa,s)$ is a \emph{deviation of Player~$i$ from $\bs$} if $\PP_{\bs}^{b_1}(H_m=h_m)>0$, $a_i\neq\sigma_i(h_m)$, and $\BFa_{-i}=\bs_{-i}(h_m)$.

\paragraph{Step 1}
    The next lemma establishes the continuity of the payoff and the minmax value with respect to the initial belief.

    \begin{Lemma}
        \label{Lemma: Continuity}
        For every MPOSG $\Gamma$, strategy profile $\bs\in\boldsymbol{\Sigma}$, Player $i\in\I$, and pair of initial beliefs $b_1,b_1'\in\Delta(\K)$,
        \begin{equation}
            \left|u_i(b_1,\bs)-u_i(b_1',\bs)\right|
            \le\left\|b_1-b_1'\right\|_1.
            \label{Equation: Continuity of the payoff}
        \end{equation}
        Moreover, for every pair of initial beliefs $b,b'\in\Delta(\K)$,
        \begin{equation}
            \left|v_i(b)-v_i(b')\right|\le\left\|b-b'\right\|_1.
            \label{Equation: Lipschitz minmax value}
        \end{equation}
    \end{Lemma}

    \begin{proof}[Proof of~\Cref{Lemma: Continuity}]
        Consider an MPOSG $\Gamma$, a strategy profile $\bs\in\boldsymbol{\Sigma}$, and a Player $i\in\I$.
        Then, for every pair of initial beliefs $b_1,b_1'\in\Delta(\K)$,
        \begin{align}
            \left|u_i(b_1,\bs)-u_i(b_1',\bs)\right|
                &=\left|\sum_{k\in\K}\left(b_1(k)-b_1'(k)\right)u_i(\delta_k,\bs)\right|
                    &&(\text{linearity})\nonumber\\
                &\le \sum_{k\in\K}\left|b_1(k)-b_1'(k)\right|\left|u_i(\delta_k,\bs)\right|
                    &&(\text{triangle inequality})\nonumber\\
                &\le \sum_{k\in\K}\left|b_1(k)-b_1'(k)\right|
                    &&(u_i(\cdot)\in[0,1])\nonumber\\
                &= \left\|b_1-b_1'\right\|_1,
                    &&(\text{def. of $\|\cdot\|_1$})\label{Equation: Continuity of payoffs}
        \end{align}
        which proves~\eqref{Equation: Continuity of the payoff}.
        Moreover, for every pair of initial beliefs $b,b'\in\Delta(\K)$,
            \begin{align*}
                &\left|v_i(b)-v_i(b')\right|\\
                    &\qquad=\left|\inf_{\bs_{-i}\in\boldsymbol{\Sigma}_{-i}}\ \sup_{\sigma_i'\in\Sigma_i}u_i\left(b,\sigma_i',\bs_{-i}\right)
                        -\inf_{\bs_{-i}\in\boldsymbol{\Sigma}_{-i}}\ \sup_{\sigma_i'\in\Sigma_i}u_i\left(b',\sigma_i',\bs_{-i}\right)\right|
                        &&\left(\text{def. of $v_i$}\right)\\
                    &\qquad\le\sup_{\bs_{-i}\in\boldsymbol{\Sigma}_{-i}}\left|\sup_{\sigma_i'\in\Sigma_i}u_i\left(b,\sigma_i',\bs_{-i}\right)
                        -\sup_{\sigma_i'\in\Sigma_i}u_i\left(b',\sigma_i',\bs_{-i}\right)\right|
                        &&(\text{property of $\inf$})\\
                    &\qquad\le\sup_{\bs_{-i}\in\boldsymbol{\Sigma}_{-i}}\ \sup_{\sigma_i'\in\Sigma_i}\left|u_i\left(b,\sigma_i',\bs_{-i}\right)-u_i\left(b',\sigma_i',\bs_{-i}\right)\right|
                        &&(\text{property of $\sup$})\\
                    &\qquad\le\left\|b-b'\right\|_1,
                        &&\left(\text{eq.}~\eqref{Equation: Continuity of payoffs}\right)
            \end{align*}
            which concludes the proof.
    \end{proof}

\paragraph{Step 2}
    Following \citet{gimbert2016values}, we construct a multiplayer stochastic game over the set of admissible histories.
    Then, we show that this construction preserves the payoffs and minmax values of the original MPOSG.

    \subparagraph{Observable payoff}
        We first establish the existence of a Borel payoff function
        defined on infinite histories.

        \begin{Lemma}
            \label{Lemma: Payoff in HMSG}
            Consider an MPOSG $\Gamma$ with initial belief $b_1\in\Delta(\K)$.
            Then, for every Player $i\in\I$, there exists a Borel mapping $\widehat f_i\colon\H_\infty\to[0,1]$ such that, for every strategy profile $\bs\in\boldsymbol{\Sigma}$,
            \begin{align}
                \widehat f_i(H_\infty)=\EE_{\bs}^{b_1}\left(f_i\givenm H_\infty\right)
                \qquad
                \PP_{\bs}^{b_1}\text{-almost surely}.
                \label{Equation: Conditional expectation}
            \end{align}
            In particular, for every Player $i\in\I$, strategy profile $\bs\in\boldsymbol{\Sigma}$, and history $h_m\in\H_m$ with $m\in \NN^*$ such that $\PP_{\bs}^{b_1}(H_m=h_m)>0$,
            \begin{equation}
                \EE_{\bs}^{b_1}\left(\widehat f_i(H_\infty)\givenm H_m=h_m\right)
                =u_i\left(b_{h_m}^{b_1},\bs[h_m]\right).
                \label{Equation: Conditional payoff}
            \end{equation}
        \end{Lemma}

        \begin{proof}[Proof of~\Cref{Lemma: Payoff in HMSG}]
            Consider an MPOSG $\Gamma$ with initial belief $b_1\in\Delta(\K)$ and a Player $i\in\I$.
            We first prove that there exists a Borel mapping $\widehat f_i\colon\H_\infty\to[0,1]$ such that, for every $\bs\in\boldsymbol{\Sigma}$,
            \[
                \widehat f_i(H_\infty)=\EE_{\bs}^{b_1}\left(f_i\givenm H_\infty\right)
                \qquad
                \PP_{\bs}^{b_1}\text{-almost surely}.
            \]
            By~\citet[Lemma~15 and Remark~17]{gimbert2016values}, there exist a Borel set $\G\subseteq\H_\infty$ and a family $\left(\mu_{h_\infty}\right)_{h_\infty\in\G}$ of probability measures on $\left(\Plays,\B(\Plays)\right)$ satisfying the following two properties:
            \begin{itemize}
                \item 
                    For every $\E\in\B(\Plays)$, the mapping $h_\infty\mapsto\mu_{h_\infty}(\E)$ is Borel measurable on $\G$.

                \item 
                    For every strategy profile $\bs\in\boldsymbol{\Sigma}$, $\E\in\B(\Plays)$, and $\W\in\B(\H_\infty)$,
                    \begin{equation}
                        \PP_{\bs}^{b_1}\left(\E\cap\left\{H_\infty\in\W\right\}\right)=\int_{\W\cap\G}\mu_{h_\infty}(\E)\,\PP_{\bs}^{b_1}\left(H_\infty\in\mathrm{d}h_\infty\right).
                        \label{Equation: Conditional distribution identity}
                    \end{equation}
                    
            \end{itemize}

            Given an infinite history $h_\infty\in\H_\infty$, define the mapping $\widehat f_i\colon\H_\infty\to[0,1]$ by
            \begin{equation}
                \widehat f_i(h_\infty)\defas
                \begin{cases}
                    \displaystyle\int_{\Plays}f_i(\play)\,\mu_{h_\infty}(\mathrm{d}\play), & \text{if }h_\infty\in\G\\
                    0, & \text{otherwise},
                \end{cases}
                \label{Equation: Definition observable payoff}
            \end{equation}
            where $\widehat{f}_i$ is Borel measurable by~\citet[Corollary~16]{gimbert2016values}.
            Then, for every strategy profile $\bs\in\boldsymbol{\Sigma}$ and $\W\in\B(\H_\infty)$,
            \begin{align*}
                &\EE_{\bs}^{b_1}\left(f_i\ind_{\{H_\infty\in\W\}}\right)\\
                    &\qquad=\int_{\Plays}f_i(\play)\left(\int_{\W\cap\G}\mu_{h_\infty}(\mathrm{d}\play)\,\PP_{\bs}^{b_1}\left(H_\infty\in\mathrm{d}h_\infty\right)\right)
                        &&\left(\text{eq.~}\eqref{Equation: Conditional distribution identity}\right)\\
                    &\qquad=\int_{\W\cap\G}\left(\int_{\Plays}f_i(\play)\,\mu_{h_\infty}(\mathrm{d}\play)\right)\PP_{\bs}^{b_1}\left(H_\infty\in\mathrm{d}h_\infty\right)
                        &&\left(\text{\citealp[Lemma~1.38 and p.~20]{kallenberg1997foundations}}\right)\\
                    &\qquad=\int_{\W}\widehat f_i(h_\infty)\,\PP_{\bs}^{b_1}\left(H_\infty\in\mathrm{d}h_\infty\right)
                        &&\left(\text{def. of }\widehat f_i\right)\\
                    &\qquad=\EE_{\bs}^{b_1}\left(\widehat f_i\left(H_\infty\right)\ind_{\{H_\infty\in\W\}}\right).
            \end{align*}
            Since $\widehat f_i$ is Borel measurable, the random variable $\widehat f_i\left(H_\infty\right)$ is measurable with respect to the $\sigma$-algebra generated by $H_\infty$.
            By definition of the conditional expectation, we deduce that $\widehat f_i$ satisfies~\eqref{Equation: Conditional expectation} for every strategy profile, which proves the first statement.

            We now prove that~\eqref{Equation: Conditional payoff} holds.
            Consider a strategy profile $\bs\in\boldsymbol{\Sigma}$ and a history $h_m\in\H_m$ with $m\in\NN^*$ such that $\PP_{\bs}^{b_1}(H_m=h_m)>0$.
            Then, 
            \begin{align*}
                \EE_{\bs}^{b_1}\left(\widehat f_i\left(H_\infty\right)\givenm H_m=h_m\right)
                    &=\EE_{\bs}^{b_1}\left(\EE_{\bs}^{b_1}\left(f_i\givenm H_\infty\right)\givenm H_m=h_m\right)
                        &&\left(\text{eq.~}\eqref{Equation: Conditional expectation}\right)\\
                    &=\EE_{\bs}^{b_1}\left(f_i\givenm H_m=h_m\right)
                        &&\left(\text{tower rule}\right)\\
                    &=u_i\left(b_{h_m}^{b_1},\bs[h_m]\right),
                        &&\left(\text{eq.~}\eqref{Equation: Continuation payoff}\right)
            \end{align*}
            which concludes the proof.
        \end{proof}

    \subparagraph{History multiplayer stochastic game}
        Consider an MPOSG $\Gamma$ with an initial belief $b_1\in\Delta(\K)$.
        The \emph{history multiplayer stochastic game} (history MSG) of $\Gamma$ starting from $b_1$ is defined by $\widehat{\Gamma}=\left(\X,(\A_i)_{i\in\I},\widehat{p},(\widehat{f}_i)_{i\in\I}\right)$,
        where:
        \begin{itemize}
            \item
                $\X\defas\H(b_1)$ is the countable set of admissible histories from $b_1$;

            \item
                $\A_i$ is the action set of Player $i\in\I$ in $\Gamma$;

            \item
                $\widehat{p}\colon\X\times\BFCA\to\Delta(\X)$ is the transition function defined by, for every state $x\in\X$ and action profile $\BFa\in\BFCA$,
                \[
                    \widehat{p}\left(\cdot\given x,\BFa\right)
                    \defas\sum_{s\in\S}\ind_{\left\{x\times(\BFa,s)=\cdot\right\}}\,p\left(s\givenm b_x^{b_1},\BFa\right).
                \]

            \item
                $\widehat f_i\colon\H_\infty\to[0,1]$ is a Borel payoff function of Player $i\in\I$ satisfying~\eqref{Equation: Conditional expectation}.
        \end{itemize}

        \smallskip\noindent\textit{Dynamics.}
            The game starting from the state $x\in\X$ is denoted by $\widehat{\Gamma}(x)$ and evolves as follows.
            At each stage $m\in\NN^*$, the players observe the current state $x_m$ and simultaneously select an action profile $\BFa_m\in\BFCA$.
            The successor state $x_{m+1}$ is then drawn according to $\widehat{p}\left(\cdot\given x_m,\BFa_m\right)$.

        \vspace{0.5em}
        \smallskip\noindent\textit{History and play.}
            A history before stage $m$ of $\widehat{\Gamma}$ is a finite sequence of states and action profiles $(x_1,\BFa_1,x_2,\ldots,\BFa_{m-1},x_m)$.
            A play of $\widehat{\Gamma}$ is an infinite sequence of states and action profiles $(x_1,\BFa_1,x_2,\BFa_2,\ldots)$.
            A history or a play of $\widehat{\Gamma}$ is \emph{admissible} if each state $x_{m+1}$ is of the form $x_m\times(\BFa_m,s_{m+1})$ with $s_{m+1}\in\S\left(b_{x_m}^{b_1},\BFa_m\right)$.
            We identify an admissible play $(x_1,\BFa_1,x_2,\BFa_2,\ldots)$ of $\widehat{\Gamma}(x)$ with the infinite history $x\times(\BFa_1,s_2,\BFa_2,s_3,\ldots)\in x\times\H_\infty$.
            
        \vspace{0.5em}
        \smallskip\noindent\textit{Strategy.}
            A strategy of Player $i\in \I$ in $\widehat{\Gamma}(x)$ is a mapping $\widehat{\sigma}_i\colon\left\{x\times h\givenm h\in\H\left(b_x^{b_1}\right)\right\}\to\Delta(\A_i)$.
            The set of strategies of Player $i$ is denoted by $\widehat\Sigma_i(x)$, the set of strategy profiles by $\widehat{\boldsymbol{\Sigma}}(x)\defas\prod_{i\in\I}\widehat\Sigma_i(x)$, and the set of strategy profiles of the players other than Player $i$ by $\widehat{\boldsymbol{\Sigma}}_{-i}(x)\defas\prod_{j\in\I\setminus\{i\}}\widehat\Sigma_j(x)$.

        \vspace{0.5em}
        \smallskip\noindent\textit{Strategy transfer.}
            Given a Player $i\in\I$ and a state $x\in\X$, define the mapping $\phi_x\colon\Sigma_i\to\widehat\Sigma_i(x)$ by, for every strategy $\sigma_i\in\Sigma_i$ and history $h\in\H\left(b_x^{b_1}\right)$,
            \begin{equation}
                \phi_x(\sigma_i)(x\times h)\defas\sigma_i(h).
                \label{Equation: Strategy correspondence}
            \end{equation}
            Intuitively, the strategy $\phi_x(\sigma_i)$ ignores the prefix $x$ of the current state and plays in $\widehat{\Gamma}(x)$ as $\sigma_i$ plays in $\Gamma\left(b_x^{b_1}\right)$.
            Given a strategy profile $\bs\in\boldsymbol{\Sigma}$ and a Player $i\in\I$, write $\Phi_x(\bs)\defas\left(\phi_x(\sigma_i)\right)_{i\in\I}$ and $\Phi_x(\bs_{-i})\defas\left(\phi_x(\sigma_j)\right)_{j\in\I\setminus\{i\}}$.
            Moreover, the mapping $\phi_x$ is surjective.
            Indeed, for every strategy $\widehat\sigma_i\in\widehat\Sigma_i(x)$, there exists a strategy $\sigma_i\in\Sigma_i$ such that $\sigma_i(h)=\widehat\sigma_i(x\times h)$ for every history $h\in\H\left(b_x^{b_1}\right)$ and thus $\phi_x(\sigma_i)=\widehat\sigma_i$.

        \vspace{0.5em}
        \smallskip\noindent\textit{Probability measure.}
            Given a state $x\in\X$ and a strategy profile $\widehat{\bs}\in\widehat{\boldsymbol{\Sigma}}(x)$, Kolmogorov's extension theorem guarantees the existence of a unique probability measure $\PP_{\widehat{\bs}}^{x}$ on $\left(x\times\H_\infty,\B\left(x\times\H_\infty\right)\right)$.
            The corresponding expectation under this measure is denoted by $\EE_{\widehat{\bs}}^{x}$.

        \vspace{0.5em}
        \smallskip\noindent\textit{Payoff.}
            Given a strategy profile $\widehat{\bs}\in\widehat{\boldsymbol{\Sigma}}(x)$, the payoff of Player $i\in\I$ in $\widehat{\Gamma}(x)$ is defined by
            \[
                \widehat u_i\left(x,\widehat{\bs}\right)\defas\EE_{\widehat{\bs}}^{x}\left(\widehat{f}_i\right)
            \]
            and the \emph{minmax value} of Player $i$ in $\widehat{\Gamma}(x)$ is
            \begin{equation}
                \widehat v_i(x)\defas\inf_{\widehat{\bs}_{-i}\in\widehat{\boldsymbol{\Sigma}}_{-i}(x)}\ \sup_{\widehat\sigma_i'\in\widehat\Sigma_i(x)}\widehat u_i\left(x,\widehat\sigma_i',\widehat{\bs}_{-i}\right).
                \label{Equation: HMSG minmax value}
            \end{equation}

    \subparagraph{Reduction}
        The next lemma shows that, for every state $x\in\X$, the games $\widehat{\Gamma}(x)$ and $\Gamma\left(b_x^{b_1}\right)$ have the same payoffs and minmax values.

        \begin{Lemma}
            \label{Lemma: Reduction}
            Consider an MPOSG $\Gamma$ with initial belief $b_1\in\Delta(\K)$ and the history MSG $\widehat{\Gamma}(x)$ with initial state $x\in\X$.
            Then, for every Player $i\in\I$ and strategy profile $\bs\in\boldsymbol{\Sigma}$,
            \begin{align}
                \widehat u_i\left(x,\Phi_{x}(\bs)\right)
                    &=u_i\left(b_x^{b_1},\bs\right).
                    \label{Equation: Payoff correspondence}
            \end{align}
            In particular, for every Player $i\in\I$,
            \begin{align}
                \widehat v_i(x)
                    &=v_i\left(b_x^{b_1}\right).
                    \label{Equation: Minmax correspondence}
            \end{align}
        \end{Lemma}

        \begin{proof}[Proof of~\Cref{Lemma: Reduction}]
            Consider an MPOSG $\Gamma$ with initial belief $b_1\in\Delta(\K)$ and the history MSG $\widehat{\Gamma}(x)$ with initial state $x=(\BFa_1,s_2,\ldots,\BFa_{m-1},s_m)\in\X$ with $m\in\NN^*$.

            We first prove that the payoffs of the two games coincide, that is,~\eqref{Equation: Payoff correspondence} holds.
            Given a strategy profile $\bs\in\boldsymbol{\Sigma}$, define the strategy profile $\bs'\in\boldsymbol{\Sigma}$ by, for every Player $i\in\I$,
            \begin{itemize}
                \item
                    At every history $(\BFa_1,s_2,\ldots,\BFa_{m'-1},s_{m'})$ with $m'\in[1\until m-1]$, Player $i$ plays the action $a_{m',i}$ recorded in $x$, that is, $\sigma_i'( (\BFa_1,s_2,\ldots,\BFa_{m'-1},s_{m'}) ) = a_{m',i}$.

                \item
                    After $x$, Player $i$ plays $\sigma_i'(x\times h)\defas\sigma_i(h)$ for every history $h\in\H$ and thus $\sigma_i'(x\times h)=\phi_x(\sigma_i)(x\times h)$ for every $h\in\H\left(b_x^{b_1}\right)$.
                    
                \item
                    At the other histories, Player $i$ plays arbitrarily.

            \end{itemize}
            \noindent Since $x\in\H_m(b_1)$, we have that $\PP_{\bs'}^{b_1}(H_m=x)>0$.

            We prove by induction on the stage $m''\ge m$ that, for every history $h\in\H_{m''-m+1}$,
            \begin{equation}
                \PP_{\Phi_x(\bs)}^{x}\left(x\times h\times\H_\infty\right)=\PP_{\bs'}^{b_1}\left(H_{m''}=x\times h\givenm H_m=x\right).
                \label{Equation: Same cylinder probabilities}
            \end{equation}

            \noindent \textit{Base case:} For $m''=m$, we have that $\H_1=\{\emptyset\}$.
            Both sides of~\eqref{Equation: Same cylinder probabilities} are equal to one because $\PP_{\Phi_x(\bs)}^{x}$ is a probability measure on $x\times\H_\infty$ and $\PP_{\bs'}^{b_1}(H_m=x)>0$.

            \medskip

            \noindent \textit{Induction case:} We assume that~\eqref{Equation: Same cylinder probabilities} holds for a stage $m''\ge m$. Consider a history $h\in\H_{m''-m+1}$, an action profile $\BFa=(a_i)_{i\in\I}\in\BFCA$, and a signal $s\in\S$.
            Then,
            \begin{align*}
                &\PP_{\bs'}^{b_1}\left(H_{m''+1}=x\times h\times(\BFa,s)\givenm H_m=x\right)\\
                    &\quad=\PP_{\bs'}^{b_1}\left(H_{m''}=x\times h\givenm H_m=x\right)\PP_{\bs'}^{b_1}\left(\BFA_{m''}=\BFa,S_{m''+1}=s\givenm H_{m''}=x\times h\right)
                        &&\left(\text{conditioning}\right)\\
                    &\quad=\PP_{\Phi_x(\bs)}^{x}\left(x\times h\times\H_\infty\right)\PP_{\bs'}^{b_1}\left(\BFA_{m''}=\BFa,S_{m''+1}=s\givenm H_{m''}=x\times h\right)
                        &&\left(\text{eq.~}\eqref{Equation: Same cylinder probabilities}\right)\\
                    &\quad=\PP_{\Phi_x(\bs)}^{x}\left(x\times h\times\H_\infty\right)\prod_{i\in\I}\sigma_i'\left(a_i\givenm x\times h\right)p\left(s\givenm b_{x\times h}^{b_1},\BFa\right)
                        &&\left(\text{def. of }b_{x\times h}^{b_1}\right)\\
                    &\quad=\PP_{\Phi_x(\bs)}^{x}\left(x\times h\times\H_\infty\right)\prod_{i\in\I}\sigma_i\left(a_i\givenm h\right)p\left(s\givenm b_{x\times h}^{b_1},\BFa\right)
                        &&\left(\text{def. of }\bs'\right)\\
                    &\quad=\PP_{\Phi_x(\bs)}^{x}\left(x\times h\times\H_\infty\right)\prod_{i\in\I}\phi_x(\sigma_i)\left(a_i\givenm x\times h\right)p\left(s\givenm b_{x\times h}^{b_1},\BFa\right)
                        &&\left(\text{def. of }\phi_x\right)\\
                    &\quad=\PP_{\Phi_x(\bs)}^{x}\left(x\times h\times\H_\infty\right)\prod_{i\in\I}\phi_x(\sigma_i)\left(a_i\givenm x\times h\right)\widehat p\left(x\times h\times(\BFa,s)\givenm x\times h,\BFa\right)
                        &&\left(\text{def. of }\widehat p\right)\\
                    &\quad=\PP_{\Phi_x(\bs)}^{x}\left(x\times h\times(\BFa,s)\times\H_\infty\right),
                        &&\left(\text{def. of }\PP_{\Phi_x(\bs)}^{x}\right)
            \end{align*}
            which proves the induction.

            Consider now a set $\W\subseteq x\times\H_\infty$ determined by finitely many stages, that is, there exist a stage $m''\ge m$ and a set $\W'\subseteq\H_{m''-m+1}$ such that $\W$ is the union of the sets $x\times h\times\H_\infty$ with $h\in\W'$.
            Therefore,
            \begin{align}
                \PP_{\Phi_x(\bs)}^{x}(\W)
                    &=\sum_{h\in\W'}\PP_{\Phi_x(\bs)}^{x}\left(x\times h\times\H_\infty\right)
                        &&\left(\text{additivity}\right)\nonumber\\
                    &=\sum_{h\in\W'}\PP_{\bs'}^{b_1}\left(H_{m''}=x\times h\givenm H_m=x\right)
                        &&\left(\text{eq.~}\eqref{Equation: Same cylinder probabilities}\right)\nonumber\\
                    &=\sum_{h\in\W'}\PP_{\bs'}^{b_1}\left(H_\infty\in x\times h\times\H_\infty\givenm H_m=x\right)
                        \nonumber\\
                    &=\PP_{\bs'}^{b_1}\left(H_\infty\in\W\givenm H_m=x\right).
                        &&\left(\text{additivity}\right)
                \label{Equation: Same law}
            \end{align}
            Since the intersection of two sets determined by finitely many stages is also determined by finitely many stages, these sets form a $\pi$-system that generates $\B\left(x\times\H_\infty\right)$.
            By Dynkin's $\pi$-$\lambda$ theorem~\citep[Theorem 2.1.6]{Durrett2019}, we get that~\eqref{Equation: Same law} holds for every Borel set $\W\subseteq x\times\H_\infty$.
            Then, for every Player $i\in\I$,
            \begin{align*}
                \widehat u_i\left(x,\Phi_x(\bs)\right)
                    &=\EE_{\Phi_x(\bs)}^{x}\left(\widehat f_i\right)
                        &&(\text{def. of $\widehat u_i$})\\
                    &=\EE_{\bs'}^{b_1}\left(\widehat f_i\left(H_\infty\right)\givenm H_m=x\right)
                        &&\left(\text{eq.~}\eqref{Equation: Same law}\right)\\
                    &=u_i\left(b_x^{b_1},\bs'[x]\right)
                        &&\left(\text{eq.~}\eqref{Equation: Conditional payoff}\right)\\
                    &=u_i\left(b_x^{b_1},\bs\right),
                        &&\left(\bs'[x]=\bs\right)
            \end{align*}
            which proves~\eqref{Equation: Payoff correspondence}.

            We now prove that the minmax values of the two games coincide, that is,~\eqref{Equation: Minmax correspondence} holds.
            Given a Player $i\in\I$, we have that,
            \begin{align*}
                v_i\left(b_x^{b_1}\right)
                    &=\inf_{\bs_{-i}\in\boldsymbol{\Sigma}_{-i}}\ \sup_{\sigma_i'\in\Sigma_i}u_i\left(b_x^{b_1},\sigma_i',\bs_{-i}\right)
                        &&\left(\text{def. of~}v_i\right)\\
                    &=\inf_{\bs_{-i}\in\boldsymbol{\Sigma}_{-i}}\ \sup_{\sigma_i'\in\Sigma_i}\widehat u_i\left(x,\phi_x(\sigma_i'),\Phi_x(\bs_{-i})\right)
                        &&\left(\text{eq.~}\eqref{Equation: Payoff correspondence}\right)\\
                    &=\inf_{\widehat{\bs}_{-i}\in\widehat{\boldsymbol{\Sigma}}_{-i}(x)}\ \sup_{\widehat\sigma_i'\in\widehat\Sigma_i(x)}\widehat u_i\left(x,\widehat\sigma_i',\widehat{\bs}_{-i}\right)
                        &&(\text{surjectivity of $\phi_x$})\\
                    &=\widehat v_i(x),
                        &&\left(\text{def. of~}\widehat{v}_i\right)
            \end{align*}
            which proves~\eqref{Equation: Minmax correspondence} and concludes the proof.
        \end{proof}

\paragraph{Step 3}
    The next lemma establishes a dynamic programming equation for the minmax value in MPOSGs.

    \begin{Lemma}
        \label{Lemma: One-step minmax identity}
        For every MPOSG $\Gamma$, initial belief $b\in\Delta(\K)$, and Player $i\in \I$,
        \begin{equation}
            v_i(b)=\min_{\BFx_{-i}\in\boldsymbol{\Delta}_{-i}}\ \max_{a_i\in\A_i}Q_i\left(b,\left(a_i,\BFx_{-i}\right)\right).
            \label{Equation: One-step minmax identity}
        \end{equation}
    \end{Lemma}

    \begin{proof}[Proof of~\Cref{Lemma: One-step minmax identity}]
        Consider an MPOSG $\Gamma$ with initial belief $b\in\Delta(\K)$ and a Player $i\in\I$.
        By~\eqref{Equation: Mixed one-step minmax expectation}, the mapping $\BFx_{-i}\mapsto\max_{a_i\in\A_i}Q_i\left(b,\left(a_i,\BFx_{-i}\right)\right)$ is a maximum of finitely many multilinear functions.
        Therefore, the mapping is continuous on the compact set $\boldsymbol{\Delta}_{-i}$ and thus attains its minimum.

        \paragraph{Lower bound}
            We first prove that 
            \begin{equation}
                v_i(b) \ge \min_{\BFx_{-i}\in\boldsymbol{\Delta}_{-i}}\ \max_{a_i\in\A_i}Q_i\left(b,\left(a_i,\BFx_{-i}\right)\right).
                \label{Equation: Minmax lower bound}
            \end{equation}
            Fix $\eps>0$ and a strategy profile $\bs_{-i}\in\boldsymbol{\Sigma}_{-i}$ with $\BFx_{-i}\defas\bs_{-i}(\emptyset)\in\boldsymbol{\Delta}_{-i}$.
            Fix an action $a_i^*\in\A_i$ such that $Q_i\left(b,\left(a_i^*,\BFx_{-i}\right)\right)=\max_{a_i\in\A_i}Q_i\left(b,\left(a_i,\BFx_{-i}\right)\right)$.
            By~\eqref{Equation: Best response}, for every action profile $\BFa_{-i}\in\BFCA_{-i}$ and admissible signal $s\in\S(b,\BFa)$ with $\BFa\defas\left(a_i^*,\BFa_{-i}\right)$, there exists an $\eps$-best response $\sigma_i^{\BFa s}\in\Sigma_i$ of Player $i$ to $\bs_{-i}[(\BFa,s)]$ in $\Gamma\left(\psi(b,\BFa,s)\right)$ such that
            \begin{align}
                &u_i\left(\psi(b,\BFa,s),\sigma_i^{\BFa s},\bs_{-i}[(\BFa,s)]\right)\nonumber\\
                    &\qquad\ge\sup_{\sigma_i'\in\Sigma_i}u_i\left(\psi(b,\BFa,s),\sigma_i',\bs_{-i}[(\BFa,s)]\right)-\eps
                        &&(\text{eq.~}\eqref{Equation: Best response})\nonumber\\
                    &\qquad\ge v_i\left(\psi(b,\BFa,s)\right)-\eps.
                        &&(\text{eq.~}\eqref{Equation: Minmax value})
                \label{Equation: Local best response}
            \end{align}
            We construct the strategy $\sigma_i'\in\Sigma_i$ as follows:
            \begin{itemize}
                \item
                    At the first stage, Player $i$ plays $a_i^*$, i.e., $\sigma_i'(\emptyset)\defas a_i^*$.
                \item
                    After $(\BFa,s)$ with $\BFa=\left(a_i^*,\BFa_{-i}\right)$ and $s\in\S(b,\BFa)$, Player $i$ then follows $\sigma_i^{\BFa s}$, i.e., $\sigma_i'[(\BFa,s)]\defas\sigma_i^{\BFa s}$.
                    At the other histories, Player $i$ plays arbitrarily.
            \end{itemize}
            Under $\left(\sigma_i',\bs_{-i}\right)$, the first action profile is $\BFa=\left(a_i^*,\BFa_{-i}\right)$ with probability $\BFx_{-i}(\BFa_{-i})$, the first signal is then drawn according to $p\left(\cdot\given b,\BFa\right)$, and the belief after $(\BFa,s)$ is $\psi(b,\BFa,s)$ by Bayes' rule.
            Then,
            \begin{align*}
                &u_i\left(b,\sigma_i',\bs_{-i}\right)\\
                    &\qquad=\EE_{\sigma_i',\bs_{-i}}^{b}\left(f_i\right)
                        &&\left(\text{def. of }u_i\right)\\
                    &\qquad=\EE_{\sigma_i',\bs_{-i}}^{b}\left(\EE_{\sigma_i',\bs_{-i}}^{b}\left(f_i\givenm H_2\right)\right)
                        &&\left(\text{tower rule}\right)\\
                    &\qquad=\sum_{\BFa_{-i}\in\BFCA_{-i}}\BFx_{-i}(\BFa_{-i})\sum_{s\in\S}p\left(s\given b,\BFa\right)\EE_{\sigma_i',\bs_{-i}}^{b}\left(f_i\givenm H_2=(\BFa,s)\right)
                        &&\left(\text{decomposition}\right)\\
                    &\qquad=\sum_{\BFa_{-i}\in\BFCA_{-i}}\BFx_{-i}(\BFa_{-i})\sum_{s\in\S}p\left(s\given b,\BFa\right)u_i\left(\psi(b,\BFa,s),\sigma_i^{\BFa s},\bs_{-i}[(\BFa,s)]\right)
                        &&\left(\text{eq.~}\eqref{Equation: Continuation payoff}\right)\\
                    &\qquad\ge\sum_{\BFa_{-i}\in\BFCA_{-i}}\BFx_{-i}(\BFa_{-i})\sum_{s\in\S}p\left(s\given b,\BFa\right)\left(v_i\left(\psi(b,\BFa,s)\right)-\eps\right)
                        &&\left(\text{eq.~}\eqref{Equation: Local best response}\right)\\
                    &\qquad=\sum_{\BFa_{-i}\in\BFCA_{-i}}\BFx_{-i}(\BFa_{-i})\,Q_i\left(b,\BFa\right)-\eps
                        &&\left(\text{def. of~}Q_i\right)\\
                    &\qquad=Q_i\left(b,\left(a_i^*,\BFx_{-i}\right)\right)-\eps
                        &&\left(\text{eq.~}\eqref{Equation: Mixed one-step minmax expectation}\right)\\
                    &\qquad=\max_{a_i\in\A_i}Q_i\left(b,\left(a_i,\BFx_{-i}\right)\right)-\eps
                        &&\left(\text{choice of }a_i^*\right)\\
                    &\qquad\ge\min_{\BFx_{-i}'\in\boldsymbol{\Delta}_{-i}}\ \max_{a_i\in\A_i}Q_i\left(b,\left(a_i,\BFx_{-i}'\right)\right)-\eps.
                        &&\left(\BFx_{-i}\in\boldsymbol{\Delta}_{-i}\right)
            \end{align*}
            Therefore, $\sup_{\sigma_i'\in\Sigma_i}u_i\left(b,\sigma_i',\bs_{-i}\right)\ge\min_{\BFx_{-i}'\in\boldsymbol{\Delta}_{-i}}\max_{a_i\in\A_i}Q_i\left(b,\left(a_i,\BFx_{-i}'\right)\right)-\eps$.
            Since $\bs_{-i}\in\boldsymbol{\Sigma}_{-i}$ was arbitrary, taking the infimum over $\bs_{-i}$ yields
            \[
                v_i(b)\ge\min_{\BFx_{-i}\in\boldsymbol{\Delta}_{-i}}\ \max_{a_i\in\A_i}Q_i\left(b,\left(a_i,\BFx_{-i}\right)\right)-\eps.
            \]
            Since $\eps>0$ was arbitrary, we deduce that
            \begin{equation*}
                v_i(b)\ge\min_{\BFx_{-i}\in\boldsymbol{\Delta}_{-i}}\ \max_{a_i\in\A_i}Q_i\left(b,\left(a_i,\BFx_{-i}\right)\right).
            \end{equation*}

        \paragraph{Upper bound}
            We now prove that
            \begin{equation}
                v_i(b)\le\min_{\BFx_{-i}\in\boldsymbol{\Delta}_{-i}}\ \max_{a_i\in\A_i}Q_i\left(b,\left(a_i,\BFx_{-i}\right)\right).
                \label{Equation: Minmax upper bound}
            \end{equation}
            Consider $\eps>0$ and an action profile $\BFx_{-i}^*=\left(x_j^*\right)_{j\in\I\setminus\{i\}}\in\boldsymbol{\Delta}_{-i}$ of the other players attaining the minimum, i.e., $\max_{a_i\in\A_i}Q_i\left(b,\left(a_i,\BFx_{-i}^*\right)\right)=\min_{\BFx_{-i}\in\boldsymbol{\Delta}_{-i}}\max_{a_i\in\A_i}Q_i\left(b,\left(a_i,\BFx_{-i}\right)\right)$.
            By definition of $v_i$, for every action profile $\BFa\in\BFCA$ and admissible signal $s\in\S(b,\BFa)$, there exists a strategy profile $\bs_{-i}^{\BFa s}\in\boldsymbol{\Sigma}_{-i}$ such that
            \begin{equation}
                \sup_{\sigma_i'\in\Sigma_i}u_i\left(\psi(b,\BFa,s),\sigma_i',\bs_{-i}^{\BFa s}\right)\le v_i\left(\psi(b,\BFa,s)\right)+\eps.
                \label{Equation: Local punishment}
            \end{equation}
            We construct the strategy profile $\bs_{-i}\in\boldsymbol{\Sigma}_{-i}$ of the other players as follows:
            \begin{itemize}
                \item
                    At the first stage, the other players play $\BFx_{-i}^*$, i.e., $\sigma_j(\emptyset)\defas x_j^*$ for every $j\in\I\setminus\{i\}$.

                \item
                    After $(\BFa,s)$ with $\BFa\in\BFCA$ and $s\in\S(b,\BFa)$, the other players then follow $\bs_{-i}^{\BFa s}$, i.e., $\bs_{-i}[(\BFa,s)]\defas\bs_{-i}^{\BFa s}$.
                    At the other histories, the players choose arbitrarily.

            \end{itemize}
            Consider an arbitrary strategy $\sigma_i'\in\Sigma_i$ and write $y_i\defas\sigma_i'(\emptyset)\in\Delta(\A_i)$.
            Under $\left(\sigma_i',\bs_{-i}\right)$, the first action profile is $\BFa=\left(a_i,\BFa_{-i}\right)$ with probability $y_i(a_i)\BFx_{-i}^*(\BFa_{-i})$, the first signal is then drawn according to $p\left(\cdot\given b,\BFa\right)$, and the belief after $(\BFa,s)$ is $\psi(b,\BFa,s)$ by Bayes' rule.
            Then,
            \begin{align*}
                &u_i\left(b,\sigma_i',\bs_{-i}\right)\\
                    &\qquad=\EE_{\sigma_i',\bs_{-i}}^{b}\left(f_i\right)
                        &&\left(\text{def. of }u_i\right)\\
                    &\qquad=\EE_{\sigma_i',\bs_{-i}}^{b}\left(\EE_{\sigma_i',\bs_{-i}}^{b}\left(f_i\givenm H_2\right)\right)
                        &&\left(\text{tower rule}\right)\\
                    &\qquad=\sum_{\BFa\in\BFCA}y_i(a_i)\BFx_{-i}^*(\BFa_{-i})\sum_{s\in\S}p\left(s\given b,\BFa\right)\EE_{\sigma_i',\bs_{-i}}^{b}\left(f_i\givenm H_2=(\BFa,s)\right)
                        &&\left(\text{distribution of }H_2\right)\\
                    &\qquad=\sum_{\BFa\in\BFCA}y_i(a_i)\BFx_{-i}^*(\BFa_{-i})\sum_{s\in\S}p\left(s\given b,\BFa\right)u_i\left(\psi(b,\BFa,s),\sigma_i'[(\BFa,s)],\bs_{-i}^{\BFa s}\right)
                        &&\left(\text{eq.~}\eqref{Equation: Continuation payoff}\right)\\
                    &\qquad\le\sum_{\BFa\in\BFCA}y_i(a_i)\BFx_{-i}^*(\BFa_{-i})\sum_{s\in\S}p\left(s\given b,\BFa\right)\left(v_i\left(\psi(b,\BFa,s)\right)+\eps\right)
                        &&\left(\text{eq.~}\eqref{Equation: Local punishment}\right)\\
                    &\qquad=\sum_{\BFa\in\BFCA}y_i(a_i)\BFx_{-i}^*(\BFa_{-i})\,Q_i(b,\BFa)+\eps
                        &&\left(\text{eq.~}\eqref{Equation: One-step minmax expectation}\right)\\
                    &\qquad=\sum_{a_i\in\A_i}y_i(a_i)\,Q_i\left(b,\left(a_i,\BFx_{-i}^*\right)\right)+\eps
                        &&\left(\text{eq.~}\eqref{Equation: Mixed one-step minmax expectation}\right)\\
                    &\qquad\le\max_{a_i\in\A_i}Q_i\left(b,\left(a_i,\BFx_{-i}^*\right)\right)+\eps
                        &&\left(y_i\in\Delta(\A_i)\right)\\
                    &\qquad=\min_{\BFx_{-i}\in\boldsymbol{\Delta}_{-i}}\ \max_{a_i\in\A_i}Q_i\left(b,\left(a_i,\BFx_{-i}\right)\right)+\eps.
                        &&\left(\text{choice of }\BFx_{-i}^*\right)
            \end{align*}
            Since $\sigma_i'\in\Sigma_i$ was arbitrary, we get that
            \[
                v_i(b)\le\sup_{\sigma_i'\in\Sigma_i}u_i\left(b,\sigma_i',\bs_{-i}\right)\le\min_{\BFx_{-i}\in\boldsymbol{\Delta}_{-i}}\ \max_{a_i\in\A_i}Q_i\left(b,\left(a_i,\BFx_{-i}\right)\right)+\eps.
            \]
            Since $\eps>0$ was arbitrary, we deduce that
            \begin{equation*}
                v_i(b)\le\min_{\BFx_{-i}\in\boldsymbol{\Delta}_{-i}}\ \max_{a_i\in\A_i}Q_i\left(b,\left(a_i,\BFx_{-i}\right)\right).
            \end{equation*}
            By combining~\eqref{Equation: Minmax lower bound} and~\eqref{Equation: Minmax upper bound}, we deduce that $v_i(b)=\min_{\BFx_{-i}\in\boldsymbol{\Delta}_{-i}}\ \max_{a_i\in\A_i}Q_i\left(b,\left(a_i,\BFx_{-i}\right)\right)$, which concludes the proof.
    \end{proof}

\paragraph{Step 4}
    The next lemma shows that the minmax value of every player in weakly communicating MPOSGs does not depend on the initial belief.

    \begin{Lemma}
        \label{Lemma: Constant minmax}
        For every weakly communicating MPOSG $\Gamma$ and Player $i\in\I$, there exists $c_i\in[0,1]$ such that, for every $b\in \Delta(\K)$,
        \begin{equation}
            v_i(b)=c_i.
            \label{Equation: Constant minmax value}
        \end{equation}
    \end{Lemma}

    \begin{proof}[Proof of~\Cref{Lemma: Constant minmax}]
        Consider a weakly communicating MPOSG $\Gamma$ and a Player $i\in\I$.
        By \Cref{Lemma: Continuity}, the mapping $v_i$ is continuous on the compact set $\Delta(\K)$.
        Therefore, it attains its minimum $\underline{c}\defas\min_{b\in\Delta(\K)}v_i(b)$ and its maximum $\overline{c}\defas\max_{b\in\Delta(\K)}v_i(b)$.
        Define the sets
        \[
            \L\defas\left\{b\in\Delta(\K)\givenm v_i(b)=\underline{c}\right\}
            \qquad\text{and}\qquad
            \U\defas\left\{b\in\Delta(\K)\givenm v_i(b)=\overline{c}\right\}.
        \]

        We first prove that $\L$ is a dominion of the opponents of Player $i$.
        Consider a belief $b\in\L$ and an action profile $\BFx_{-i}^*\in\boldsymbol{\Delta}_{-i}$ attaining the minimum in~\eqref{Equation: One-step minmax identity}.
        Fix an action profile $\BFa_{-i}^*\in\BFCA_{-i}$ such that $\BFx_{-i}^*\left(\BFa_{-i}^*\right)>0$.
        Consider an action $a_i\in\A_i$ and write $\BFa\defas\left(a_i,\BFa_{-i}\right)$ for every $\BFa_{-i}\in\BFCA_{-i}$.
        Then,
        \begin{align*}
            \underline{c}
                &=\sum_{\BFa_{-i}\in\BFCA_{-i}}\BFx_{-i}^*(\BFa_{-i})\,\underline{c}
                    &&\left(\BFx_{-i}^*\in\boldsymbol{\Delta}_{-i}\right)\\
                &=\sum_{\BFa_{-i}\in\BFCA_{-i}}\BFx_{-i}^*(\BFa_{-i})\sum_{s\in\S(b,\BFa)}p\left(s\given b,\BFa\right)\underline{c}
                    &&\left(p(\cdot\given b,\BFa)\in\Delta(\S)\right)\\
                &\le\sum_{\BFa_{-i}\in\BFCA_{-i}}\BFx_{-i}^*(\BFa_{-i})\sum_{s\in\S(b,\BFa)}p\left(s\given b,\BFa\right)v_i\left(\psi(b,\BFa,s)\right)
                    &&\left(\text{def. of }\underline{c}\right)\\
                &=\sum_{\BFa_{-i}\in\BFCA_{-i}}\BFx_{-i}^*(\BFa_{-i})\,Q_i(b,\BFa)
                    &&\left(\text{eq.~}\eqref{Equation: One-step minmax expectation}\right)\\
                &=Q_i\left(b,\left(a_i,\BFx_{-i}^*\right)\right)
                    &&\left(\text{eq.~}\eqref{Equation: Mixed one-step minmax expectation}\right)\\
                &\le\max_{a_i'\in\A_i}Q_i\left(b,\left(a_i',\BFx_{-i}^*\right)\right)
                    &&\left(a_i\in\A_i\right)\\
                &=v_i(b)
                    &&\left(\text{eq.~}\eqref{Equation: One-step minmax identity}\right)\\
                &=\underline{c}.
                    &&\left(b\in\L\right)
        \end{align*}
        Therefore,
        \[
            \sum_{\BFa_{-i}\in\BFCA_{-i}}\BFx_{-i}^*(\BFa_{-i})\sum_{s\in\S(b,\BFa)}p\left(s\given b,\BFa\right)\left(v_i\left(\psi(b,\BFa,s)\right)-\underline{c}\right)=0.
        \]
        By definition of $\underline{c}$, every term of this sum is nonnegative and is thus equal to zero.
        Because $\BFx_{-i}^*\left(\BFa_{-i}^*\right)>0$ and $p\left(s\given b,\BFa\right)>0$ for every admissible signal $s\in\S(b,\BFa)$ with $\BFa=\left(a_i,\BFa_{-i}^*\right)$, we deduce that $v_i\left(\psi(b,\BFa,s)\right)=\underline{c}$ for every signal $s\in\S(b,\BFa)$.
        Therefore, we get that $\Succ\left(b,\left(a_i,\BFa_{-i}^*\right)\right)\subseteq\L$.
        Since $a_i\in\A_i$ and $b\in\L$ were arbitrary, the set $\L$ satisfies~\eqref{Equation: Opponents-dominion}.
        Moreover, the set $\L$ is nonempty by definition of $\underline{c}$ and closed by continuity of $v_i$.
        Therefore, we get that $\L$ is a dominion of the opponents of Player $i$.

        We now prove that $\U$ is a dominion of Player $i$.    
        Consider a belief $b\in\U$ and an action profile $\BFx_{-i}\in\boldsymbol{\Delta}_{-i}$ such that $\BFx_{-i}(\BFa_{-i})>0$ for every action profile $\BFa_{-i}\in\BFCA_{-i}$.
        Fix an action $a_i^*\in\A_i$ such that $Q_i\left(b,\left(a_i^*,\BFx_{-i}\right)\right)=\max_{a_i\in\A_i}Q_i\left(b,\left(a_i,\BFx_{-i}\right)\right)$ and write $\BFa\defas\left(a_i^*,\BFa_{-i}\right)$ for every action profile $\BFa_{-i}\in\BFCA_{-i}$.
        Then,
        \begin{align*}
            \overline{c}
                &=v_i(b)
                    &&\left(b\in\U\right)\\
                &\le\max_{a_i\in\A_i}Q_i\left(b,\left(a_i,\BFx_{-i}\right)\right)
                    &&\left(\text{eq.~}\eqref{Equation: One-step minmax identity}\right)\\
                &=Q_i\left(b,\left(a_i^*,\BFx_{-i}\right)\right)
                    &&\left(\text{choice of }a_i^*\right)\\
                &=\sum_{\BFa_{-i}\in\BFCA_{-i}}\BFx_{-i}(\BFa_{-i})\,Q_i(b,\BFa)
                    &&\left(\text{eq.~}\eqref{Equation: Mixed one-step minmax expectation}\right)\\
                &=\sum_{\BFa_{-i}\in\BFCA_{-i}}\BFx_{-i}(\BFa_{-i})\sum_{s\in\S(b,\BFa)}p\left(s\given b,\BFa\right)v_i\left(\psi(b,\BFa,s)\right)
                    &&\left(\text{eq.~}\eqref{Equation: One-step minmax expectation}\right)\\
                &\le\sum_{\BFa_{-i}\in\BFCA_{-i}}\BFx_{-i}(\BFa_{-i})\sum_{s\in\S(b,\BFa)}p\left(s\given b,\BFa\right)\overline{c}
                    &&\left(\text{def. of }\overline{c}\right)\\
                &=\sum_{\BFa_{-i}\in\BFCA_{-i}}\BFx_{-i}(\BFa_{-i})\,\overline{c}
                    &&\left(p(\cdot\given b,\BFa)\in\Delta(\S)\right)\\
                &=\overline{c}.
                    &&\left(\BFx_{-i}\in\boldsymbol{\Delta}_{-i}\right)
        \end{align*}
        Therefore,
        \[
            \sum_{\BFa_{-i}\in\BFCA_{-i}}\BFx_{-i}(\BFa_{-i})\sum_{s\in\S(b,\BFa)}p\left(s\given b,\BFa\right)\left(\overline{c}-v_i\left(\psi(b,\BFa,s)\right)\right)=0.
        \]
        By definition of $\overline{c}$, every term of this sum is nonnegative and is thus equal to zero.
        Because $\BFx_{-i}(\BFa_{-i})>0$ and $p\left(s\given b,\BFa\right)>0$ for every action profile $\BFa_{-i}\in\BFCA_{-i}$ and admissible signal $s\in\S(b,\BFa)$, we deduce that $v_i\left(\psi(b,\BFa,s)\right)=\overline{c}$ for every such $\BFa_{-i}$ and $s$, so that $\Succ\left(b,\left(a_i^*,\BFa_{-i}\right)\right)\subseteq\U$ for every $\BFa_{-i}\in\BFCA_{-i}$.
        Since $b\in\U$ was arbitrary, the set $\U$ satisfies~\eqref{Equation: Player-dominion}.
        Moreover, the set $\U$ is nonempty by definition of $\overline{c}$ and closed by continuity of $v_i$.
        Therefore, the set $\U$ is a dominion of Player $i$.

        Because $\Gamma$ is weakly communicating, there exists a belief $b^*\in\U\cap\L$.
        Therefore, we have that $\underline{c}=v_i(b^*)=\overline{c}$.
        By definition of $\underline{c}$ and $\overline{c}$, we have that $\underline{c}\le v_i(b)\le\overline{c}$ for every belief $b\in\Delta(\K)$.
        Since $\underline{c}=\overline{c}$, it follows that $v_i(b)=\underline{c}$ for every belief $b\in\Delta(\K)$.
        Therefore, we deduce that~\eqref{Equation: Constant minmax value} holds with $c_i\defas\underline{c}\in[0,1]$, which concludes the proof.
    \end{proof}

\paragraph{Step 5}
    The next lemma establishes the existence of a pure strategy profile that gives every player at least their minmax value minus $\eps$ after every history of positive probability.

    \begin{Lemma}
        \label{Lemma: Pure acceptable profile}
        Consider an MPOSG $\Gamma$ such that, for every Player $i\in\I$, there exists $c_i\in[0,1]$ satisfying $v_i(b)=c_i$ for every belief $b\in\Delta(\K)$.
        Then, for every initial belief $b_1\in\Delta(\K)$ and $\eps>0$, there exists a pure strategy profile $\bs\in\boldsymbol{\Sigma}^\Pure$ such that, for every history $h_m\in\H_m$ with $m\in\NN^*$ satisfying $\PP_{\bs}^{b_1}(H_m=h_m)>0$ and Player $i\in\I$,
        \begin{equation}
            u_i\left(b_{h_m}^{b_1},\bs[h_m]\right)\ge c_i-\eps.
            \label{Equation: Pure individual rationality}
        \end{equation}
    \end{Lemma}

    \begin{proof}[Proof of~\Cref{Lemma: Pure acceptable profile}]
        Consider an MPOSG $\Gamma$ such that, for every Player $i\in\I$, there exists $c_i\in[0,1]$ satisfying $v_i(b)=c_i$ for every belief $b\in\Delta(\K)$.
        Fix an initial belief $b_1\in\Delta(\K)$ and $\eps>0$.
        Consider the history MSG $\widehat{\Gamma}$ of $\Gamma$ starting from $b_1$ and define the set
        \[
            \W\defas\left\{h_\infty\in\H_\infty\givenm\widehat f_i(h_\infty)\ge c_i-\eps\text{ for every Player }i\in\I\right\}.
        \]

        We first prove that there exists a pure strategy profile $\bs\in\boldsymbol{\Sigma}^\Pure$ such that
        \begin{equation}
            \PP_{\bs}^{b_1}\left(H_\infty\in\W\right)=1.
            \label{Equation: Pure good event}
        \end{equation}
        The game $\widehat{\Gamma}(\emptyset)$ is a multiplayer stochastic game with a countable state space $\X$, finite action sets, and bounded Borel payoff functions.
        Therefore, by~\citet[Theorem~3]{par-FS}, there exists a strategy profile $\widehat{\bs}\in\widehat{\boldsymbol{\Sigma}}(\emptyset)$ such that, for every state $x\in\X$ and Player $i\in\I$,
        \[
            \widehat u_i\left(x,\widehat{\bs}_x\right)\ge\widehat v_i(x)-\eps,
        \]
        where $\widehat{\bs}_x\in\widehat{\boldsymbol{\Sigma}}(x)$ is the restriction of $\widehat{\bs}$ to the set $\left\{x\times h\givenm h\in\H\left(b_x^{b_1}\right)\right\}$, that is, its continuation in the subgame $\widehat{\Gamma}(x)$ that starts at the unique admissible history of $\widehat{\Gamma}(\emptyset)$ whose last state is $x$.
        By the surjectivity of $\phi_\emptyset$, there exists a strategy profile $\bs'\in\boldsymbol{\Sigma}$ such that $\Phi_\emptyset(\bs')=\widehat{\bs}$.
        Therefore, by~\eqref{Equation: Strategy correspondence}, we get that $\Phi_x\left(\bs'[x]\right)=\widehat{\bs}_x$ for every state $x\in\X$.
        Then, for every state $x\in\X$ and Player $i\in\I$,
        \begin{align}
            u_i\left(b_x^{b_1},\bs'[x]\right)
                &=\widehat u_i\left(x,\Phi_x\left(\bs'[x]\right)\right)
                    &&\left(\text{eq.~}\eqref{Equation: Payoff correspondence}\right)\nonumber\\
                &=\widehat u_i\left(x,\widehat{\bs}_x\right)
                    &&\left(\Phi_x\left(\bs'[x]\right)=\widehat{\bs}_x\right)\nonumber\\
                &\ge\widehat v_i(x)-\eps
                    &&\left(\text{choice of }\widehat{\bs}\right)\nonumber\\
                &=v_i\left(b_x^{b_1}\right)-\eps
                    &&\left(\text{eq.~}\eqref{Equation: Minmax correspondence}\right)\nonumber\\
                &=c_i-\eps.
                    &&\left(v_i(\cdot)=c_i\right)
            \label{Equation: Acceptable continuation payoff}
        \end{align}
        Therefore, for every Player $i\in\I$ and history $h_m\in\H_m$ with $m\in\NN^*$ such that $\PP_{\bs'}^{b_1}(H_m=h_m)>0$,
        \begin{align*}
            \EE_{\bs'}^{b_1}\left(\widehat f_i\left(H_\infty\right)\givenm H_m=h_m\right)
                &=u_i\left(b_{h_m}^{b_1},\bs'[h_m]\right)
                    &&\left(\text{eq.~}\eqref{Equation: Conditional payoff}\right)\\
                &\ge c_i-\eps.
                    &&\left(\text{eq.~}\eqref{Equation: Acceptable continuation payoff}\right)
        \end{align*}
        We deduce that, for every Player $i\in\I$ and stage $m\in\NN^*$,
        \[
            \EE_{\bs'}^{b_1}\left(\widehat f_i\left(H_\infty\right)\givenm H_m\right)\ge c_i-\eps,
            \qquad\PP_{\bs'}^{b_1}\text{-almost surely}.
        \]
        By Lévy's upward theorem~\citep[Theorem 14.2, p.~134]{williams1991probability}, for every Player $i\in\I$, $\EE_{\bs'}^{b_1}\left(\widehat f_i\left(H_\infty\right)\givenm H_m\right)$ converges to $\EE_{\bs'}^{b_1}\left(\widehat f_i\left(H_\infty\right)\givenm H_\infty\right)$ as $m\to\infty$, $\PP_{\bs'}^{b_1}$-almost surely.
        By \Cref{Lemma: Payoff in HMSG}, we have that $\widehat f_i$ is Borel measurable and thus $\EE_{\bs'}^{b_1}\left(\widehat f_i\left(H_\infty\right)\givenm H_\infty\right)=\widehat f_i\left(H_\infty\right)$ holds $\PP_{\bs'}^{b_1}$-almost surely.
        Therefore, for every Player $i\in\I$,
        \begin{equation}
            \widehat f_i\left(H_\infty\right)\ge c_i-\eps
            \qquad\PP_{\bs'}^{b_1}\text{-almost surely}.
            \label{Equation: Almost sure bound}
        \end{equation}
        Moreover, since $\I$ is finite,
        \begin{align}
            \PP_{\bs'}^{b_1}\left(H_\infty\in\W\right)
                &=1-\PP_{\bs'}^{b_1}\left(H_\infty\notin\W\right)
                    &&\left(\text{complement}\right)\nonumber\\
                &=1-\PP_{\bs'}^{b_1}\left(\bigcup_{i\in\I}\left\{\widehat f_i\left(H_\infty\right)<c_i-\eps\right\}\right)
                    &&\left(\text{def. of }\W\right)\nonumber\\
                &\ge1-\sum_{i\in\I}\PP_{\bs'}^{b_1}\left(\widehat f_i\left(H_\infty\right)<c_i-\eps\right)\nonumber\\
                &=1.
                    &&\left(\text{eq.~}\eqref{Equation: Almost sure bound}\right)
            \label{Equation: Good event}
        \end{align}
        By~\citet{aumann1964mixed}, the strategy profile $\bs'$ is equivalent to a probability distribution over pure strategy profiles, that is, there exists a probability measure $\nu$ on $\boldsymbol{\Sigma}^\Pure$ such that, for every Borel set $\E\subseteq\Plays$,
        \[
            \PP_{\bs'}^{b_1}(\E)=\int_{\boldsymbol{\Sigma}^\Pure}\PP_{\bs''}^{b_1}(\E)\,\nu(\mathrm{d}\bs'').
        \]
        Then,
        \begin{align*}
            1
                &=\PP_{\bs'}^{b_1}\left(H_\infty\in\W\right)
                    &&\left(\text{eq.~}\eqref{Equation: Good event}\right)\\
                &=\int_{\boldsymbol{\Sigma}^\Pure}\PP_{\bs''}^{b_1}\left(H_\infty\in\W\right)\,\nu(\mathrm{d}\bs'').
                    &&\left(\text{choice of }\nu\right)
        \end{align*}
        Therefore, $\PP_{\bs''}^{b_1}\left(H_\infty\in\W\right)=1$ for $\nu$-almost every $\bs''\in\boldsymbol{\Sigma}^\Pure$.
        Because $\nu$ is a probability measure, there exists a pure strategy profile $\bs\in\boldsymbol{\Sigma}^\Pure$ satisfying~\eqref{Equation: Pure good event}.

        We now prove that the pure strategy profile $\bs$ satisfies~\eqref{Equation: Pure individual rationality}.
        Consider a history $h_m\in\H_m$ with $m\in\NN^*$ such that $\PP_{\bs}^{b_1}(H_m=h_m)>0$ and a Player $i\in\I$.
        Then, 
        \begin{align}
            \PP_{\bs}^{b_1}\left(\{H_\infty\notin\W\}\cap\{H_m=h_m\}\right)
                & \le \PP_{\bs}^{b_1}\left(H_\infty\notin\W\right)
                    &&\left(\text{monotonicity}\right)\nonumber\\
                & = 0.
                    &&\left(\text{eq.~}\eqref{Equation: Pure good event}\right)
            \label{Equation: Monotonicity}
        \end{align}
        Therefore,
        \begin{align*}
            u_i\left(b_{h_m}^{b_1},\bs[h_m]\right)
                &=\EE_{\bs}^{b_1}\left(\widehat f_i\left(H_\infty\right)\givenm H_m=h_m\right)
                    &&\left(\text{eq.~}\eqref{Equation: Conditional payoff}\right)\\
                &=\EE_{\bs}^{b_1}\left(\widehat f_i\left(H_\infty\right)\ind_{\{H_\infty\in\W\}}\givenm H_m=h_m\right)
                    &&\left(\text{linearity}\right)\\
                &\qquad+\EE_{\bs}^{b_1}\left(\widehat f_i\left(H_\infty\right)\ind_{\{H_\infty\notin\W\}}\givenm H_m=h_m\right)\\
                &\ge\EE_{\bs}^{b_1}\left(\widehat f_i\left(H_\infty\right)\ind_{\{H_\infty\in\W\}}\givenm H_m=h_m\right)
                    &&\left(\widehat f_i\ge0\right)\\
                &\ge\left(c_i-\eps\right)\PP_{\bs}^{b_1}\left(H_\infty\in\W\givenm H_m=h_m\right)
                    &&\left(\text{def. of }\W\right)\\
                &=\left(c_i-\eps\right)\left(1-\PP_{\bs}^{b_1}\left(H_\infty\notin\W\givenm H_m=h_m\right)\right)
                    &&\left(\text{complement}\right)\\
                &=\left(c_i-\eps\right)\left(1-\frac{\PP_{\bs}^{b_1}\left(\{H_\infty\notin\W\}\cap\{H_m=h_m\}\right)}{\PP_{\bs}^{b_1}\left(H_m=h_m\right)}\right)
                    &&\left(\PP_{\bs}^{b_1}\left(H_m=h_m\right)>0\right)\\
                &=c_i-\eps.
                    &&\left(\text{eq.~}\eqref{Equation: Monotonicity}\right)
        \end{align*}
        Since the history $h_m$ and the Player $i$ were arbitrary, we deduce that~\eqref{Equation: Pure individual rationality} holds, which concludes the proof.
    \end{proof}

\paragraph{Final step}
    We can now prove~\Cref{Theorem: Weakly Communicating MPOSG has approx-NE}, i.e., every weakly communicating MPOSG with Borel prefix-independent payoffs has an $\eps$-consistent Nash equilibrium that is pure on the path.

    \begin{proof}[Proof of~\Cref{Theorem: Weakly Communicating MPOSG has approx-NE}]
        Consider a weakly communicating MPOSG $\Gamma$ with Borel prefix-independent payoffs, an initial belief $b_1\in\Delta(\K)$, and $\eps>0$.
        By \Cref{Lemma: Constant minmax}, for every Player $i\in\I$, there exists $c_i\in[0,1]$ such that $v_i(b)=c_i$ for every belief $b\in\Delta(\K)$.
        Therefore, by \Cref{Lemma: Pure acceptable profile}, there exists a pure strategy profile $\bs^*\in\boldsymbol{\Sigma}^\Pure$ such that, for every Player $i\in\I$ and history $h_m\in\H_m$ with $m\in\NN^*$ satisfying $\PP_{\bs^*}^{b_1}(H_m=h_m)>0$,
        \begin{equation}
            u_i\left(b_{h_m}^{b_1},\bs^*[h_m]\right)\ge c_i-\frac{\eps}{2}.
            \label{Equation: Acceptable path payoff}
        \end{equation}
        Consider a deviation $\widetilde{h}\in \H(b_1)$ of Player $i\in\I$ from the strategy profile $\bs^*$.
        By definition of $v_i$, there exists a strategy profile $\bs_{-i}^{\widetilde{h}}\in\boldsymbol{\Sigma}_{-i}$ of the other players such that
        \begin{equation}
            \sup_{\sigma_i'\in\Sigma_i}u_i\left(b_{\widetilde{h}}^{b_1},\sigma_i',\bs_{-i}^{\widetilde{h}}\right)\le v_i\left(b_{\widetilde{h}}^{b_1}\right)+\frac{\eps}{2}=c_i+\frac{\eps}{2}.
            \label{Equation: Punishment bound}
        \end{equation}
        Fix an arbitrary strategy $\sigma_i^{\widetilde{h}}\in\Sigma_i$ and let $\bs^{\widetilde{h}}\defas\left(\sigma_i^{\widetilde{h}},\bs_{-i}^{\widetilde{h}}\right)$.

        We first define a strategy profile $\bs\in\boldsymbol{\Sigma}$ and show that it is pure on the path.
        Intuitively, $\bs$ follows $\bs^*$ until a deviation $\widetilde{h}$ of some player from $\bs^*$ occurs and then follows $\bs^{\widetilde{h}}$.
        Formally, given a Player $i\in\I$ and a history $h_m\in\H_m$ with $m\in\NN^*$, define the strategy $\sigma_i$ by
        \[
            \sigma_i(h_m)\defas
            \begin{cases}
                \sigma_i^{\widetilde{h}}(h'), & \text{if }h_m=\widetilde{h}\times h'\text{ with }\widetilde{h}\text{ a deviation of some player from }\bs^*\text{ and }h'\in\H,\\
                \sigma_i^*(h_m), & \text{otherwise}.
            \end{cases}
        \]
        Consider a deviation $h_m\times(\BFa,s)$ of a Player $i\in\I$ from $\bs^*$, where $h_m$ is the history at which Player $i$ deviates.
        Since $\sigma_i^*$ selects the action $a_i\neq\sigma_i^*(h_m)$ with probability zero, we have that the deviation $h_m\times(\BFa,s)$ has probability zero under $\PP_{\bs^*}^{b_1}$.
        Since the Player $i$ and the deviation $h_m\times(\BFa,s)$ were arbitrary, every history extending a deviation of some player from $\bs^*$ has probability zero under $\PP_{\bs^*}^{b_1}$.
        Therefore, by definition of $\bs$, every history at which $\bs$ and $\bs^*$ differ has probability zero under $\PP_{\bs^*}^{b_1}$.
        In particular, $\bs$ coincides with $\bs^*$ at every history having positive probability under $\PP_{\bs}^{b_1}$.
        By~\Cref{Lemma: Same weights}, we deduce that, for every history $h_m\in\H_m$ with $m\in\NN^*$,
        \begin{equation}
            \PP_{\bs}^{b_1}\left(H_m=h_m\right)=\PP_{\bs^*}^{b_1}\left(H_m=h_m\right).
            \label{Equation: Same history probabilities}
        \end{equation}
        Since $\bs^*$ is a pure strategy profile, we deduce that $\bs$ is pure on the path.

        We now prove that $\bs$ is an $\eps$-consistent Nash equilibrium of $\Gamma(b_1)$.
        Consider a Player $i\in\I$ and a history $h_m\in\H_m$ with $m\in\NN^*$ such that $\PP_{\bs}^{b_1}(H_m=h_m)>0$.
        By~\citet{aumann1964mixed}, every strategy $\sigma_i'\in\Sigma_i$ is equivalent to a probability distribution over pure strategies and thus $u_i\left(b_{h_m}^{b_1},\sigma_i',\bs_{-i}[h_m]\right)$ is an average of payoffs $u_i\left(b_{h_m}^{b_1},\sigma_i'',\bs_{-i}[h_m]\right)$ with $\sigma_i''\in\Sigma_i^\Pure$.
        Therefore, it is enough to prove~\eqref{Equation: Consistent Nash equilibrium under prefix independence} for every pure strategy $\sigma_i'\in\Sigma_i^\Pure$.
        Consider a pure strategy $\sigma_i'\in\Sigma_i^\Pure$.
        Given a stage $m'\in\NN^*$, define the set of histories at which the strategies $\sigma_i'$ and $\sigma_i^*[h_m]$ first differ by
        \[
            \D_{m'}\defas\left\{h_{m'}\in\H_{m'}\givenm
            \begin{array}{l}
                \sigma_i'(h_{m'})\neq\sigma_i^*(h_m\times h_{m'})\text{ and}\\
                \sigma_i'(\overline{h})=\sigma_i^*(h_m\times\overline{h})\text{ for every strict prefix }\overline{h}\text{ of }h_{m'}
            \end{array}\right\}.
        \]
        Define the first stage at which the strategies $\sigma_i'$ and $\sigma_i^*[h_m]$ of Player $i$ select different actions by
        \[
            M\defas\inf\left\{m'\in\NN^*\givenm H_{m'}\in\D_{m'}\right\}
        \]
        with $\inf\emptyset\defas\infty$.
        
        Consider a history $h_{\overline{m}+1}\in\H_{\overline{m}+1}$ with $\overline{m}\in\NN^*$ such that $\sigma_i'(\overline{h})=\sigma_i^*(h_m\times\overline{h})$ for every strict prefix $\overline{h}$ of $h_{\overline{m}+1}$.
        Consider a strict prefix $\overline{h}$ of $h_{\overline{m}+1}$ having positive probability under $\PP_{\bs[h_m]}^{b_{h_m}^{b_1}}$.
        By~\eqref{Equation: Same history probabilities}, we get that $h_m\times\overline{h}$ has positive probability under $\PP_{\bs^*}^{b_1}$.
        Therefore, both strategy profiles $\left(\sigma_i',\bs_{-i}[h_m]\right)$ and $\bs[h_m]$ select the action profile $\bs^*(h_m\times\overline{h})$ at $\overline{h}$.
        Since the prefix $\overline{h}$ was arbitrary, we deduce that
        \begin{align}
            \PP_{\sigma_i',\bs_{-i}[h_m]}^{b_{h_m}^{b_1}}\left(H_{\overline{m}+1}=h_{\overline{m}+1}\right)=\PP_{\bs[h_m]}^{b_{h_m}^{b_1}}\left(H_{\overline{m}+1}=h_{\overline{m}+1}\right)
                &&(\text{by proposition~\ref{Lemma: Same weights}})
            \label{Equation: Common weights}
        \end{align}
        and, for every sequence $\play\in{(\K\times\BFCA\times\S)}^{\overline{m}}$ whose history is $h_{\overline{m}+1}$,
        \begin{align}
            \PP_{\sigma_i',\bs_{-i}[h_m]}^{b_{h_m}^{b_1}}\left(\play\times\Plays\right)=\PP_{\bs[h_m]}^{b_{h_m}^{b_1}}\left(\play\times\Plays\right).
                &&(\text{by proposition~\ref{Lemma: Same weights}})
            \label{Equation: Common cylinder weights}
        \end{align}

        We now show that $f_i\ind_{\{M=\infty\}}$ has the same expectation under both strategy profiles.
        On the event $\{M=\infty\}$, we have that Player $i$ never deviates from $\bs^*[h_m]$ and thus both strategy profiles select the same actions at every stage.
        Given $m_0\in\NN^*$, consider an event $\E\subseteq\Plays$ determined by the first $m_0$ stages, i.e., $\E=\E'\times\Plays$ for some $\E'\subseteq{(\K\times\BFCA\times\S)}^{m_0}$.
        Given a stage $\overline{m}\ge m_0$, let $\E_{\overline{m}}$ be the set of sequences $\play\in\E'\times{(\K\times\BFCA\times\S)}^{\overline{m}-m_0}$ whose history $h_{\overline{m}+1}$ satisfies $\sigma_i'(\overline{h})=\sigma_i^*(h_m\times\overline{h})$ for every strict prefix $\overline{h}$ of $h_{\overline{m}+1}$.
        By definition of $M$, the event $\{M>\overline{m}\}$ occurs when $\sigma_i'(\overline{h})=\sigma_i^*(h_m\times\overline{h})$ for every strict prefix $\overline{h}$ of $H_{\overline{m}+1}$.
        Since $\E=\E'\times\Plays$ and $\overline{m}\ge m_0$, we deduce that $\E\cap\{M>\overline{m}\}=\E_{\overline{m}}\times\Plays$.
        Therefore,
        \begin{align}
            \PP_{\sigma_i',\bs_{-i}[h_m]}^{b_{h_m}^{b_1}}\left(\E\cap\{M=\infty\}\right)
                &=\lim_{\overline{m}\to\infty}\PP_{\sigma_i',\bs_{-i}[h_m]}^{b_{h_m}^{b_1}}\left(\E\cap\{M>\overline{m}\}\right)
                    &&\left(\text{continuity from above}\right)\nonumber\\
                &=\lim_{\overline{m}\to\infty}\sum_{\play\in\E_{\overline{m}}}\PP_{\sigma_i',\bs_{-i}[h_m]}^{b_{h_m}^{b_1}}\left(\play\times\Plays\right)
                    &&\left(\text{finite additivity}\right)\nonumber\\
                &=\lim_{\overline{m}\to\infty}\sum_{\play\in\E_{\overline{m}}}\PP_{\bs[h_m]}^{b_{h_m}^{b_1}}\left(\play\times\Plays\right)
                    &&\left(\text{eq.~}\eqref{Equation: Common cylinder weights}\right)\nonumber\\
                &=\lim_{\overline{m}\to\infty}\PP_{\bs[h_m]}^{b_{h_m}^{b_1}}\left(\E\cap\{M>\overline{m}\}\right)
                    &&\left(\text{finite additivity}\right)\nonumber\\
                &=\PP_{\bs[h_m]}^{b_{h_m}^{b_1}}\left(\E\cap\{M=\infty\}\right).
                    &&\left(\text{continuity from above}\right)
            \label{Equation: Equality on finite events}
        \end{align}
        Since $m_0$ and $\E$ were arbitrary,~\eqref{Equation: Equality on finite events} holds for every event $\E\subseteq\Plays$ determined by finitely many stages.
        The intersection of two events determined by finitely many stages is also determined by finitely many stages and thus these events form a $\pi$-system that generates $\B(\Plays)$.
        By Dynkin's $\pi$-$\lambda$ theorem, we get that~\eqref{Equation: Equality on finite events} holds for every Borel set $\E\subseteq\Plays$.
        Therefore,
        \begin{equation}
            \EE_{\sigma_i',\bs_{-i}[h_m]}^{b_{h_m}^{b_1}}\left(f_i\ind_{\{M=\infty\}}\right)=\EE_{\bs[h_m]}^{b_{h_m}^{b_1}}\left(f_i\ind_{\{M=\infty\}}\right).
            \label{Equation: Equality on M infinite}
        \end{equation}

        On the event $\{M=m'\}$ with $m'\in\NN^*$, consider a history $h_{m'}\in\D_{m'}$ such that $\PP_{\bs[h_m]}^{b_{h_m}^{b_1}}\left(H_{m'}=h_{m'}\right)>0$.
        By~\eqref{Equation: Same history probabilities}, we get that $h_m\times h_{m'}$ has positive probability under $\PP_{\bs^*}^{b_1}$.
        Moreover, \Cref{Lemma: Same weights} shows that $\bs$ and $\bs^*$ assign the same probability to $\play\times\Plays$ for every sequence $\play\in{(\K\times\BFCA\times\S)}^{\overline{m}}$ with $\overline{m}\in\NN^*$.
        Therefore,
        \begin{align}
            \EE_{\bs[h_m]}^{b_{h_m}^{b_1}}\left(f_i\givenm H_{m'}=h_{m'}\right)
                &=\EE_{\bs}^{b_1}\left(f_i\givenm H_{m+m'-1}=h_m\times h_{m'}\right)
                    &&\left(\text{eq.~}\eqref{Equation: Continuation payoff}\right)\nonumber\\
                &=\EE_{\bs^*}^{b_1}\left(f_i\givenm H_{m+m'-1}=h_m\times h_{m'}\right)
                    \nonumber\\
                &=u_i\left(b_{h_m\times h_{m'}}^{b_1},\bs^*[h_m\times h_{m'}]\right)
                    &&\left(\text{eq.~}\eqref{Equation: Continuation payoff}\right)\nonumber\\
                &\ge c_i-\frac{\eps}{2}.
                    &&\left(\text{eq.~}\eqref{Equation: Acceptable path payoff}\right)
            \label{Equation: Path payoff at stage M}
        \end{align}
        Define the action profile $\BFa_{h_{m'}}\defas\left(\sigma_i'(h_{m'}),\bs_{-i}^*(h_m\times h_{m'})\right)$ and consider the history $\widetilde{h}\defas h_m\times h_{m'}\times(\BFa_{h_{m'}},s)$ with a signal $s\in\S\left(b_{h_m\times h_{m'}}^{b_1},\BFa_{h_{m'}}\right)$.
        Since $\sigma_i'(h_{m'})\neq\sigma_i^*(h_m\times h_{m'})$, the history $\widetilde{h}$ is a deviation of Player $i$ from $\bs^*$.
        Therefore,
        \begin{align}
            \EE_{\sigma_i',\bs_{-i}[h_m]}^{b_{h_m}^{b_1}}\left(f_i\givenm H_{m'+1}=h_{m'}\times(\BFa_{h_{m'}},s)\right)
                &=u_i\left(b_{\widetilde{h}}^{b_1},\sigma_i'[h_{m'}\times(\BFa_{h_{m'}},s)],\bs_{-i}[\widetilde{h}]\right)
                    &&\left(\text{eq.~}\eqref{Equation: Continuation payoff}\right)\nonumber\\
                &=u_i\left(b_{\widetilde{h}}^{b_1},\sigma_i'[h_{m'}\times(\BFa_{h_{m'}},s)],\bs_{-i}^{\widetilde{h}}\right)
                    &&\left(\text{def. of }\bs\right)\nonumber\\
                &\le c_i+\frac{\eps}{2}.
                    &&\left(\text{eq.~}\eqref{Equation: Punishment bound}\right)
            \label{Equation: Punishment payoff at stage M}
        \end{align}
        Since the signal $s$ was arbitrary, we deduce that
        \begin{align}
            \EE_{\sigma_i',\bs_{-i}[h_m]}^{b_{h_m}^{b_1}}\left(f_i\givenm H_{m'}=h_{m'}\right)
                &=\sum_{s\in\S\left(b_{h_m\times h_{m'}}^{b_1},\BFa_{h_{m'}}\right)}p\left(s\givenm b_{h_m\times h_{m'}}^{b_1},\BFa_{h_{m'}}\right)\nonumber\\
                &\qquad\cdot\EE_{\sigma_i',\bs_{-i}[h_m]}^{b_{h_m}^{b_1}}\left(f_i\givenm H_{m'+1}=h_{m'}\times(\BFa_{h_{m'}},s)\right)
                    &&\left(\text{conditioning}\right)\nonumber\\
                &\le c_i+\frac{\eps}{2}.
                    &&\left(\text{eq.~}\eqref{Equation: Punishment payoff at stage M}\right)
            \label{Equation: Deviation payoff at stage M}
        \end{align}
        Subtracting~\eqref{Equation: Path payoff at stage M} from~\eqref{Equation: Deviation payoff at stage M}, we get that
        \begin{equation}
            \EE_{\sigma_i',\bs_{-i}[h_m]}^{b_{h_m}^{b_1}}\left(f_i\givenm H_{m'}=h_{m'}\right)-\EE_{\bs[h_m]}^{b_{h_m}^{b_1}}\left(f_i\givenm H_{m'}=h_{m'}\right)\le\left(c_i+\frac{\eps}{2}\right)-\left(c_i-\frac{\eps}{2}\right)=\eps.
            \label{Equation: Gain at stage M}
        \end{equation}
        Since the stage $m'$ and the history $h_{m'}$ were arbitrary, we deduce that
        \begin{align*}
            &u_i\left(b_{h_m}^{b_1},\sigma_i',\bs_{-i}[h_m]\right)-u_i\left(b_{h_m}^{b_1},\bs[h_m]\right)\\
                &\quad=\EE_{\sigma_i',\bs_{-i}[h_m]}^{b_{h_m}^{b_1}}\left(f_i\right)-\EE_{\bs[h_m]}^{b_{h_m}^{b_1}}\left(f_i\right)
                    &&\left(\text{def. of }u_i\right)\\
                &\quad=\EE_{\sigma_i',\bs_{-i}[h_m]}^{b_{h_m}^{b_1}}\left(f_i\ind_{\{M=\infty\}}\right)-\EE_{\bs[h_m]}^{b_{h_m}^{b_1}}\left(f_i\ind_{\{M=\infty\}}\right)\\
                &\quad\qquad+\sum_{m'\in\NN^*}\left(\EE_{\sigma_i',\bs_{-i}[h_m]}^{b_{h_m}^{b_1}}\left(f_i\ind_{\{M=m'\}}\right)-\EE_{\bs[h_m]}^{b_{h_m}^{b_1}}\left(f_i\ind_{\{M=m'\}}\right)\right)
                    &&\left(\text{decomposition}\right)\\
                &\quad=\sum_{m'\in\NN^*}\left(\EE_{\sigma_i',\bs_{-i}[h_m]}^{b_{h_m}^{b_1}}\left(f_i\ind_{\{M=m'\}}\right)-\EE_{\bs[h_m]}^{b_{h_m}^{b_1}}\left(f_i\ind_{\{M=m'\}}\right)\right)
                    &&\left(\text{eq.~}\eqref{Equation: Equality on M infinite}\right)\\
                &\quad=\sum_{m'\in\NN^*}\sum_{h_{m'}\in\D_{m'}}\left(\EE_{\sigma_i',\bs_{-i}[h_m]}^{b_{h_m}^{b_1}}\left(f_i\ind_{\{H_{m'}=h_{m'}\}}\right)-\EE_{\bs[h_m]}^{b_{h_m}^{b_1}}\left(f_i\ind_{\{H_{m'}=h_{m'}\}}\right)\right)
                    &&\left(\text{def. of }M\right)\\
                &\quad=\sum_{m'\in\NN^*}\sum_{h_{m'}\in\D_{m'}}\PP_{\bs[h_m]}^{b_{h_m}^{b_1}}\left(H_{m'}=h_{m'}\right)\\
                &\quad\qquad\cdot\left(\EE_{\sigma_i',\bs_{-i}[h_m]}^{b_{h_m}^{b_1}}\left(f_i\givenm H_{m'}=h_{m'}\right)-\EE_{\bs[h_m]}^{b_{h_m}^{b_1}}\left(f_i\givenm H_{m'}=h_{m'}\right)\right)
                    &&\left(\text{eq.~}\eqref{Equation: Common weights}\right)\\
                &\quad\le\eps\sum_{m'\in\NN^*}\sum_{h_{m'}\in\D_{m'}}\PP_{\bs[h_m]}^{b_{h_m}^{b_1}}\left(H_{m'}=h_{m'}\right)
                    &&\left(\text{eq.~}\eqref{Equation: Gain at stage M}\right)\\
                &\quad=\eps\,\PP_{\bs[h_m]}^{b_{h_m}^{b_1}}\left(M<\infty\right)
                    &&\left(\text{def. of }M\right)\\
                &\quad\le\eps.
        \end{align*}
        Therefore, we get that~\eqref{Equation: Consistent Nash equilibrium under prefix independence} holds for every pure strategy $\sigma_i'\in\Sigma_i^\Pure$ and thus for every strategy $\sigma_i'\in\Sigma_i$.
        Since the history $h_m$ and the Player $i$ were arbitrary, the equivalence between~\eqref{Equation: Consistent Nash equilibrium} and~\eqref{Equation: Consistent Nash equilibrium under prefix independence} shows that the strategy profile $\bs$ is an $\eps$-consistent Nash equilibrium of $\Gamma(b_1)$ that is pure on the path, which concludes the proof.
    \end{proof}

\section*{Acknowledgments}
    This research was partially supported by the Austrian Science Fund (FWF) 10.55776/COE12 and by the ERC CoG 863818 (ForM-SMArt) grant.

\section*{Declaration of Generative AI Use}
    The authors conceived the research project and developed the mathematical ideas and proof strategies.
    ChatGPT (GPT-6.2 Astra, OpenAI) and Claude (Opus 5.5, Anthropic) were used to prepare preliminary drafts of the proofs and to refine the wording.
    The authors take full responsibility for the content of the manuscript.
    
\bibliographystyle{plainnat}
\bibliography{refs}

\appendix

\crefalias{section}{appendix}

\section{Proof of Proposition~\ref{Proposition: Nash versus consistent Nash equilibria}}
\label{Appendix: Nash versus consistent Nash equilibria}

    \begin{proof}[Proof of Proposition~\ref{Proposition: Nash versus consistent Nash equilibria}]

        We prove each statement in turn.
       
        \vspace{1em}\smallskip\noindent\textit{First statement.}
            We prove that every $\eps$-consistent Nash equilibrium is an $\eps$-Nash equilibrium in MPOSGs with Borel payoffs.
            Consider an MPOSG $\Gamma$, an initial belief $b_1\in\Delta(\K)$, $\eps\ge0$, and an $\eps$-consistent Nash equilibrium $\bs\in\boldsymbol{\Sigma}$ of $\Gamma(b_1)$.
            Consider a Player $i\in\I$ and a strategy $\sigma_i'\in\Sigma_i$.
            Then, we have that \Cref{Definition: Consistent Nash equilibrium} applies to $m=1$, $h_1=\emptyset$, and the strategy $\sigma_i'$.
            Therefore, $\bs$ is an $\eps$-Nash equilibrium of $\Gamma(b_1)$, which proves the first statement.

        \vspace{1em}\smallskip\noindent\textit{Second statement.}
            We prove that a strategy profile is an exact Nash equilibrium if and only if it is an exact consistent Nash equilibrium in MPOSGs with Borel payoffs.
            Consider an MPOSG $\Gamma$, an initial belief $b_1\in\Delta(\K)$, and a strategy profile $\bs\in\boldsymbol{\Sigma}$.
            We first show that if $\bs$ is an exact Nash equilibrium of $\Gamma(b_1)$, then it is an exact consistent Nash equilibrium of $\Gamma(b_1)$.
            Consider a Player $i\in\I$, a history $h_m\in\H_m$ with $m\in\NN^*$ such that $\PP_{\bs}^{b_1}(H_m=h_m)>0$, and a strategy $\sigma_i'\in\Sigma_i$ such that $\sigma_i'(h)=\sigma_i(h)$ for every history $h\in\H\setminus\left(h_m\times\H\right)$.
            By definition of $\sigma_i'$, the strategies $\sigma_i'$ and $\sigma_i$ coincide outside $h_m\times\H$ and thus at every strict prefix of $h_m$.
            Therefore, \Cref{Lemma: Same weights} shows that $\left(\sigma_i',\bs_{-i}\right)$ and $\bs$ assign the same probability to $\{H_m=h_m\}$ and thus to $\{H_m\neq h_m\}$.
            Moreover, consider a sequence $\play'\in{(\K\times\BFCA\times\S)}^{\overline{m}}$ with $\overline{m}\in\NN^*$ such that $\play'\times\Plays\subseteq\{H_m\neq h_m\}$.
            We have that $\left(\sigma_i',\bs_{-i}\right)$ and $\bs$ coincide at every strict prefix of the history $h'$ of $\play'$.
            Therefore, \Cref{Lemma: Same weights} shows that $\left(\sigma_i',\bs_{-i}\right)$ and $\bs$ assign the same probability to $\play'\times\Plays$.
            Since the sequence $\play'$ was arbitrary, finite additivity shows that $\left(\sigma_i',\bs_{-i}\right)$ and $\bs$ assign the same probability to every event $\E\subseteq\{H_m\neq h_m\}$ determined by finitely many stages.
            The intersection of two events determined by finitely many stages is also determined by finitely many stages, and thus these events form a $\pi$-system that generates the Borel subsets of $\{H_m\neq h_m\}$.
            By Dynkin's $\pi$-$\lambda$ theorem, we get that $\left(\sigma_i',\bs_{-i}\right)$ and $\bs$ assign the same probability to every Borel subset of $\{H_m\neq h_m\}$.
            Therefore,
            \begin{align*}
                0&\ge u_i\left(b_1,\sigma_i',\bs_{-i}\right)-u_i\left(b_1,\bs\right)
                    &&\left(\text{eq.~}\eqref{Equation: Nash equilibrium}\right)\\
                &=\EE_{\sigma_i',\bs_{-i}}^{b_1}\left(f_i\ind_{\{H_m=h_m\}}\right)-\EE_{\bs}^{b_1}\left(f_i\ind_{\{H_m=h_m\}}\right)\\
                &=\PP_{\bs}^{b_1}(H_m=h_m)\left(\EE_{\sigma_i',\bs_{-i}}^{b_1}\left(f_i\givenm H_m=h_m\right)-\EE_{\bs}^{b_1}\left(f_i\givenm H_m=h_m\right)\right).
            \end{align*}
            Because $\PP_{\bs}^{b_1}(H_m=h_m)>0$, we deduce that~\eqref{Equation: Consistent Nash equilibrium} holds.
            Since the Player $i$, the history $h_m$, and the strategy $\sigma_i'$ were arbitrary, we deduce that $\bs$ is an exact consistent Nash equilibrium of $\Gamma(b_1)$.
            Finally, the converse holds by the first statement of~\Cref{Proposition: Nash versus consistent Nash equilibria} with $\eps=0$.

        \vspace{1em}\smallskip\noindent\textit{Third statement.}
            We prove that there exists an $\eps$-Nash equilibrium that is not an $\eps$-consistent Nash equilibrium in MPOSGs with Borel prefix-independent payoffs.
            Consider $\eps\in(0,1)$ and the MPOSG $\Gamma=\left(\I,\K,(\A_i)_{i\in\I},\S,p,(f_i)_{i\in\I}\right)$, where $\I=\{1,2\}$, $\K=\{q_0,q_R,q_1,q_2\}$, $\S=\{s_R,s\}$, and $\A_1=\A_2=\{0,1\}$, with initial belief $\delta_{q_0}$.
            The transition function is defined by, for every action profile $\BFa=(a_1,a_2)\in\BFCA$,
            \begin{align*}
                p\left(q_R,s_R\given q_0,\BFa\right)&\defas\eps, & p\left(q_1,s\given q_0,\BFa\right)&\defas1-\eps,\\
                p\left(q_1,s\given q_R,\BFa\right)&\defas\ind_{\{a_1=a_2\}}, & p\left(q_2,s\given q_R,\BFa\right)&\defas\ind_{\{a_1\neq a_2\}},
            \end{align*}
            and $p(q_i,s\given q_i,\BFa)\defas1$ for every Player $i\in\I$.
            The payoff functions are defined by, for every Player $i\in\I$ and play $\play=\left(k_m,\BFa_m,s_{m+1}\right)_{m\in\NN^*}\in\Plays$,
            \[
                f_i(\play)\defas\liminf_{m'\to\infty}\frac{1}{m'}\sum_{m=1}^{m'}\ind_{\{k_m=q_i\}}.
            \]
            These payoff functions are Borel and prefix-independent.
            Because the play reaches one of the absorbing states $q_1$ and $q_2$ by stage $3$, we get that $f_1+f_2=1$ almost surely under every strategy profile.
            Consider $\bs\in\boldsymbol{\Sigma}^\Pure$ in which both players select action $0$ at every history.
            Since both players select the same action at the second stage, the play is absorbed in $q_1$ almost surely under $\bs$ and thus $u_1(\delta_{q_0},\bs)=1$ and $u_2(\delta_{q_0},\bs)=0$.

            We first prove that $\bs$ is an $\eps$-Nash equilibrium of $\Gamma(\delta_{q_0})$.
            Since $u_1\left(\delta_{q_0},\sigma_1',\sigma_2\right)\le1=u_1(\delta_{q_0},\bs)$ for every strategy $\sigma_1'\in\Sigma_1$, we deduce that~\eqref{Equation: Nash equilibrium} holds for Player~$1$.
            Moreover, consider a strategy $\sigma_2'\in\Sigma_2$.
            Because the state $q_2$ can only be reached from the state $q_R$, we deduce that
            \[
                u_2\left(\delta_{q_0},\sigma_2',\sigma_1\right)\le\PP_{\sigma_2',\sigma_1}^{\delta_{q_0}}\left(K_2=q_R\right)=\eps=u_2\left(\delta_{q_0},\bs\right)+\eps.
            \]
            Therefore, $\bs$ is an $\eps$-Nash equilibrium of $\Gamma(\delta_{q_0})$.

            We now prove that $\bs$ is not an $\eps$-consistent Nash equilibrium of $\Gamma(\delta_{q_0})$.
            Since these payoff functions are prefix-independent, it is enough to find a history that occurs with positive probability under $\bs$ and a strategy of Player~$2$ for which~\eqref{Equation: Consistent Nash equilibrium under prefix independence} does not hold.
            Consider the history $h_2\defas\left((0,0),s_R\right)\in\H_2$, which satisfies $\PP_{\bs}^{\delta_{q_0}}(H_2=h_2)=\eps>0$ and $b_{h_2}^{\delta_{q_0}}=\delta_{q_R}$.
            Under the continuation strategy profile $\bs[h_2]$, both players select action $0$ at the first stage, and thus $u_2(\delta_{q_R},\bs[h_2])=0$.
            Consider the strategy $\sigma_2'\in\Sigma_2$ that selects action $1$ at every history.
            Because $\sigma_1[h_2]$ selects action $0$ at the first stage, the play moves from $q_R$ to $q_2$ under $\left(\sigma_2',\sigma_1[h_2]\right)$, and thus
            \[
                u_2\left(\delta_{q_R},\sigma_2',\sigma_1[h_2]\right)=1>\eps=u_2\left(\delta_{q_R},\bs[h_2]\right)+\eps.
            \]
            Therefore, $\bs$ is not an $\eps$-consistent Nash equilibrium of $\Gamma(\delta_{q_0})$, which concludes the proof.
    \end{proof}

\section{Proof of Proposition~\ref{Proposition: Weakly communicating MDP}}
\label{Appendix: Weakly communicating MDP}

    \begin{proof}[Proof of~\Cref{Proposition: Weakly communicating MDP}]
        We prove~\eqref{Equation: SI} by assuming that the MDP is weakly communicating in Puterman's sense.
        Because the state is observed, every successor belief is a Dirac measure and thus it suffices to consider dominions as subsets of $\K$.
        Therefore, a nonempty set $\C\subseteq\K$ is a player dominion if
        \[
            \forall k\in\C,\quad \exists a\in\A,\qquad p\left(\C\givenm k,a\right)=1,
        \]
        whereas a nonempty set $\D\subseteq\K$ is an opponents' dominion if
        \[
            \forall k\in\D,\quad \forall a\in\A,\qquad p\left(\D\givenm k,a\right)=1.
        \]
        Intuitively, the player can keep the state in a player dominion, whereas no action leads outside an opponents' dominion.

        Consider a player dominion $\C$ and an opponents' dominion $\D$.
        By definition of $\C$, there exists a pure stationary strategy under which the state remains in $\C$ forever.
        Since $\C$ is finite, there exists a state $c\in\C$ that is visited infinitely often with positive probability.
        By~\eqref{Equation: Transience}, we have that $c\in\C\cap\overline{\K}$.
        Because every opponents' dominion is also a player dominion, the same argument yields that there exists a state $d\in\D\cap\overline{\K}$.
        By~\eqref{Equation: Accessibility}, every state of $\overline{\K}$ is reached from $d$ with positive probability.
        Moreover, since no action leads outside $\D$ from a state of $\D$, we have that $\PP_{\sigma}^{\delta_d}\left(K_m\in\D\right)=1$ for every strategy $\sigma\in\Sigma$ and stage $m\in\NN^*$.
        Therefore, we have that $\overline{\K}\subseteq\D$ and thus $c\in\C\cap\D$, which proves~\eqref{Equation: SI}.
    \end{proof}

\section{Proof of Proposition~\ref{Proposition: Unichain MPOSG}}
\label{Appendix: Unichain MPOSG}

    \begin{proof}[Proof of~\Cref{Proposition: Unichain MPOSG}]
        Consider a belief-stationary (resp., history-dependent) unichain MPOSG $\Gamma$.

        We show that $\Gamma$ is weakly communicating.
        Consider a Player $i\in\I$, dominions $\C_i\in\mathfrak{C}_i$ and $\D_{-i}\in\mathfrak{D}_{-i}$, and initial beliefs $b_1\in\C_i$ and $b_1'\in\D_{-i}$.
        By~\eqref{Equation: Player-dominion}, there exists a pure belief-stationary strategy $\widetilde{\sigma}_i\in\Sigma_i^\PBS$ such that, for every belief $b\in\C_i$ and $\BFa_{-i}\in\BFCA_{-i}$,
        \[
            \Succ\left(b,\left(\widetilde{\sigma}_i(b),\BFa_{-i}\right)\right)\subseteq\C_i.
        \]
        Similarly, by~\eqref{Equation: Opponents-dominion}, there exists a pure belief-stationary strategy profile $\widetilde{\bs}_{-i}\in\boldsymbol{\Sigma}_{-i}^\PBS$ such that, for every belief $b\in\D_{-i}$ and $a_i\in\A_i$,
        \[
            \Succ\left(b,\left(a_i,\widetilde{\bs}_{-i}(b)\right)\right)\subseteq\D_{-i}.
        \]

        In the belief-stationary case, consider the strategy profile $\bs\defas(\widetilde{\sigma}_i,\widetilde{\bs}_{-i})\in\boldsymbol{\Sigma}^\PBS$.
        In the history-dependent case, consider instead a pure strategy profile $\bs\in\boldsymbol{\Sigma}^\Pure$ such that $\sigma_i(h_m)=\widetilde{\sigma}_i(b_{h_m}^{b_1})$ for every history $h_m\in\H(b_1)$ and $\bs_{-i}(h_m)=\widetilde{\bs}_{-i}(b_{h_m}^{b_1'})$ for every history $h_m\in\H(b_1')$.
        We prove by induction on $m\in\NN^*$ that
        \begin{equation}
            \PP_{\bs}^{b_1}\left(B_m^{b_1}\in\C_i\right)=1
            \qquad\text{and}\qquad
            \PP_{\bs}^{b_1'}\left(B_m^{b_1'}\in\D_{-i}\right)=1.
            \label{Equation: Invariance of dominions}
        \end{equation}

        \noindent\textit{Base case:}
        We first consider the base case $m=1$. 
        Because $b_1\in\C_i$ and $b_1'\in\D_{-i}$, we have that both equalities hold.

        \medskip

        \noindent\textit{Induction case:}
        We now assume that~\eqref{Equation: Invariance of dominions} holds for a stage $m\in\NN^*$.
        Consider a history $h_m\in\H_m$ such that $\PP_{\bs}^{b_1}(H_m=h_m)>0$.
        By the induction hypothesis, we have that $b_{h_m}^{b_1}\in\C_i$.
        Moreover, by construction of $\bs$, Player $i$ selects $\widetilde{\sigma}_i(b_{h_m}^{b_1})$ at $h_m$.
        By construction of $\widetilde{\sigma}_i$, we get that 
        \[
            \PP_{\bs}^{b_1}\left(B_{m+1}^{b_1}\in\C_i\givenm H_m=h_m\right)=1.
        \]
        Since $h_m$ was arbitrary, we get that $\PP_{\bs}^{b_1}(B_{m+1}^{b_1}\in\C_i)=1$.
        Similarly, by construction of $\widetilde{\bs}_{-i}$ and the induction hypothesis, we get that $\PP_{\bs}^{b_1'}(B_{m+1}^{b_1'}\in\D_{-i})=1$, which proves the induction.

        Because $\Gamma$ is belief-stationary (resp., history-dependent) unichain and $\bs\in\boldsymbol{\Sigma}^\PBS$ (resp., $\bs\in\boldsymbol{\Sigma}^\Pure$), there exists a belief $\overline{b}\in\Delta(\K)$ satisfying~\eqref{Equation: Unichain condition}.
        Combining~\eqref{Equation: Unichain condition} and~\eqref{Equation: Invariance of dominions}, we deduce that, for every $\eps>0$,
        \[
            \PP_{\bs}^{b_1}\left(\exists m\in\NN^*:B_m^{b_1}\in\C_i\text{ and }\left\|B_m^{b_1}-\overline{b}\right\|_1\le\eps\right)>0
        \]
        and
        \[
            \PP_{\bs}^{b_1'}\left(\exists m\in\NN^*:B_m^{b_1'}\in\D_{-i}\text{ and }\left\|B_m^{b_1'}-\overline{b}\right\|_1\le\eps\right)>0.
        \]
        Because $\C_i$ and $\D_{-i}$ are closed, we deduce that $\overline{b}\in\C_i$ and $\overline{b}\in\D_{-i}$.
        Therefore, we have that $\overline{b}\in\C_i\cap\D_{-i}$.
        Since Player $i$ and the dominions $\C_i$ and $\D_{-i}$ were arbitrary, we deduce that~\eqref{Equation: SI} holds, which concludes the proof.
    \end{proof}

\end{document}